\documentclass[11pt]{article}
\usepackage[T1]{fontenc}
\usepackage{lmodern}
\usepackage[letterpaper,margin=1in]{geometry}
\usepackage{amsmath,amssymb,amsthm,mathtools}
\usepackage{graphicx,booktabs}
\usepackage[numbers,square]{natbib}
\usepackage[hidelinks,bookmarksdepth=2]{hyperref}
\allowdisplaybreaks[1]

\numberwithin{equation}{section}
\newtheorem{theorem}{Theorem}
\newtheorem{lemma}{Lemma}
\newtheorem{proposition}{Proposition}

\newcommand{\R}{\mathbb R}
\newcommand{\E}{\mathbb E}
\newcommand{\Pp}{\mathbb P}
\newcommand{\tr}{\operatorname{tr}}
\newcommand{\Cov}{\operatorname{Cov}}
\newcommand{\N}{\mathcal N}
\newcommand{\lmax}{\lambda_{\max}}
\title{Finite-sample bounds for mean estimation with an estimated scale}
\author{Bogdan Rubtsov\\[3pt]\small Independent researcher, Dubai, United Arab Emirates}
\date{}
\hypersetup{pdftitle={Finite-sample bounds for mean estimation with an estimated scale},pdfauthor={Bogdan Rubtsov}}
\begin{document}
\maketitle
\begin{abstract}
For heavy-tailed data the sample average can be far from the mean, because one large observation may dominate it. Some robust estimators do not need the variance, and their error bound is, in the limit, that of the average for Gaussian data. We prove bounds of this kind for finite samples, assuming only a finite variance, for an estimator that fits the mean and a scale by one convex minimization. With probability at least \(1-\delta\) its error is at most \(K\sigma\sqrt{2\log(1/\delta)/N}\), where \(\sigma\) is the standard deviation and \(K\) is explicit. For \(N=5{,}000\) we have \(K=1.3117\) at \(\delta=0.05\) and \(K=1.1478\) at \(\delta=0.001\), and \(K\to1\) as \(\delta\to0\) and \(\log(1/\delta)/N\to0\). For several means estimated together, the Euclidean error satisfies a bound of the same form with a larger explicit \(K\), where \(\sigma\) is the largest standard deviation over all directions. The proof divides the possible scales into a few ranges and bounds the error probability on each, by inequalities verified by computer. Under a condition on the tail we obtain confidence intervals, also for comparisons chosen after looking at the data.
\end{abstract}


\section{Introduction}

An auditor wants to estimate the mean invoice of a shop from a random sample. The difficulty is that a few invoices are very large. Our example consists of the 18,873 invoices that an online retailer issued in twelve months \cite{uci}. One percent of them make up 17\% of the total amount, and the largest one, about a hundred times the mean, adds more than \pounds10 to the average of a sample of 5,000 invoices whenever it is drawn. If we discard the large invoices, we underestimate the mean. If we give them full weight, the answer depends on which of them happened to be drawn.

Let \(X_1,\dots,X_N\) be independent observations with a common distribution that has mean \(\mu\) and variance \(\sigma^2<\infty\), and let \(\bar X\) be their average. If the distribution is Gaussian, then
\begin{equation}\label{eq:gaussavg}
 \Pp\Bigl\{|\bar X-\mu|>\sigma\sqrt{\frac{2L}N}\Bigr\}\le\delta,\qquad L=\log(1/\delta),
\end{equation}
for every \(0<\delta<1\). We call \(\delta\) the \emph{level}. With the standard deviation of the invoices, \(N=5{,}000\) and \(\delta=0.001\), this error bound is \pounds62. If only the variance is known, the general bound for the average is Chebyshev's, \(\sigma/\sqrt{\delta N}\), which is \pounds526. (These bounds are rounded up.) Chebyshev's bound is nearly attained. Let \(X_i\) take a value \(b>0\) with probability \(p=\delta/N\) and the value zero otherwise, so that \(\sigma=b\sqrt{p(1-p)}\le b\sqrt p\). With probability close to \(\delta\) the value \(b\) occurs in the sample, and then
\[
 \bar X\ge\frac bN\ge\frac\sigma{\sqrt{\delta N}},
\]
while the mean is only \(b\delta/N\).

A better estimator has to reduce the weight of distant observations. We look for an estimator \(\widehat\mu\) and a number \(K\), as close to one as possible, such that
\begin{equation}\label{eq:goal}
 \Pp\Bigl\{|\widehat\mu-\mu|>K\sigma\sqrt{\frac{2L}N}\Bigr\}\le\delta
\end{equation}
for \emph{all} distributions with a finite variance. We call \(K\) the \emph{multiplier}. Catoni \cite{catoni} constructed an estimator with a multiplier that tends to one if a bound on the variance is known, and Lee and Valiant \cite{lv} obtained this without knowing the variance. Their result is a limit theorem for \(\delta\to0\) and \(L/N\to0\), and it does not say which \(K\) is valid for given \(N\) and \(\delta\).

We prove \eqref{eq:goal} with explicit \(K\) for an estimator that is computed together with a scale, by minimizing the convex function
\[
 \sum_{i=1}^N\sqrt{s^2+2(X_i-\theta)^2}-(N-Q)s
\]
over all real \(\theta\) and \(s\ge0\). For one mean it is due to Sun \cite{sun}. The constant \(Q\) is chosen in advance and depends on \(\delta\). If the minimizer \((\widehat\mu,\widehat s)\) has \(\widehat s>0\), then
\[
 \widehat\mu=\frac{\sum_iW_iX_i}{\sum_iW_i},\qquad W_i=\frac{\widehat s}{\sqrt{\widehat s^2+2(X_i-\widehat\mu)^2}},\qquad \sum_i(1-W_i)=Q .
\]
Thus \(\widehat\mu\) is a weighted average in which distant observations have small weights, and \(Q\), which is only a few units, is the total weight removed from the sample. The last equation determines \(\widehat s\), and \(\sigma\) need not be known.

\begin{figure}[t]
\centering
\includegraphics[width=\linewidth]{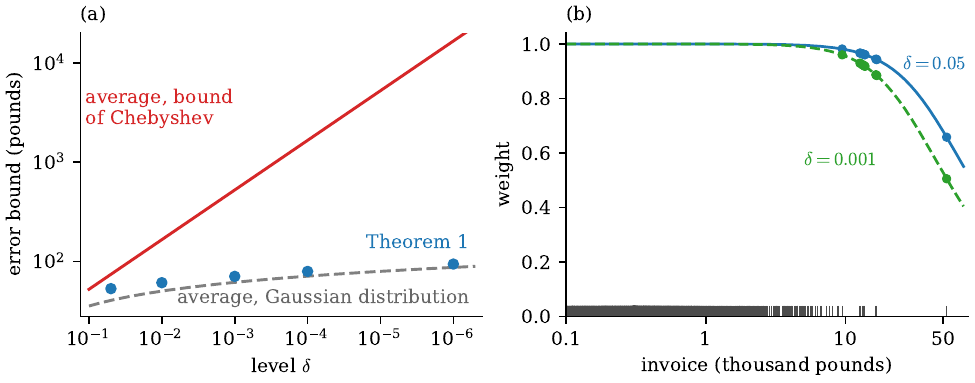}
\caption{(a) Error bounds in pounds for the mean invoice at \(N=5{,}000\). (b) The weights \(W_i\) in a sample of this size that contains the largest invoice of the file. Dots mark the twelve largest invoices of the sample, and the ticks at the bottom mark all invoices. Almost all invoices have weights close to one, while the largest has the weight 0.51 for \(\delta=0.001\).}
\label{fig:intro}
\end{figure}

In the example with \(N=5{,}000\) and \(\delta=0.001\) we obtain \(K=1.1478\), and the error bound for the mean invoice is \pounds71 instead of \pounds526. Both numbers contain the standard deviation of all invoices, which the auditor does not know; we return to this point below. Figure~\ref{fig:intro}(a) shows the bounds for other levels; the gain over the average is smaller when \(\delta\) is larger. The multiplier tends to one as \(\delta\to0\) and \(L/N\to0\) (Theorem~\ref{thm:sun}).

With the Euclidean norm in place of the absolute value, the same estimator can be used for several means, for example for the mean invoices of twelve months. The bound is then for the Euclidean norm of the error, and \(\sigma^2\) is the largest variance in any direction (Theorem~\ref{thm:vector}). Table~\ref{tab:intro} shows some of the multipliers. Since such a bound holds for all linear combinations of the means at once, one may look at the data first and then decide which months to compare.

\begin{table}[htbp]\centering
\caption{Multipliers \(K\) at \(N=5{,}000\) for \(d\) means, from Theorems~\ref{thm:sun} and \ref{thm:vector}, rounded up.}\label{tab:intro}
\begin{tabular}{rrrrr}\toprule
\(d\)&\(\delta=0.05\)&\(\delta=0.01\)&\(\delta=0.001\)&\(\delta=10^{-6}\)\\\midrule
1&1.312&1.215&1.148&1.080\\
2&1.598&1.445&1.339&1.250\\
5&2.070&1.833&1.659&1.455\\
20&3.459&2.975&2.615&2.166\\
\bottomrule\end{tabular}
\end{table}

The idea of the proof is as follows. If the scale were a fixed number, the estimate could be too large only if a certain sum of independent terms is large, and Markov's inequality would bound the probability of this event, as in \cite{catoni}. The difficulty is that the scale depends on the whole sample. We therefore divide the possible scales into a few ranges, and for each range we construct a product of factors \(1+bz_i+Bz_i^2\), where \(z_i\) is the \(i\)th observation, shifted and divided by fixed numbers, such that the product is large whenever the error is too large and the scale lies in this range. Its expectation involves only the mean and the variance of the observations, so the resulting bound holds for all distributions. There remain inequalities between explicit functions of one or two variables, which we verify by interval arithmetic.

If an upper bound for \(\sigma\) is known, \eqref{eq:goal} gives a confidence interval for the mean. A finite variance alone does not provide one: in the example with two values the sample usually consists of zeros and tells us nothing about \(\sigma\). A condition on the shape of the tail is sufficient (Theorem~\ref{thm:region}). In Section~\ref{sec:invoices} we use it to compare the six months with the highest sample averages with the other six, so the groups are chosen from the same data. The theorems are proved in Sections~\ref{sec:exist} to \ref{sec:region}, and Section~\ref{sec:computer} describes the verification by computer.

\subsection{Related work}\label{sec:related}

\emph{One mean.} The closest result is due to Sun \cite[Theorem~3.5]{sun}, who bounds the error of the same estimator with \(\log(N/\delta)\) in place of \(\log(1/\delta)\), for a scale restricted to an interval that depends on the distribution. We allow all scales, and our bound contains \(\log(1/\delta)\) with an explicit factor. Devroye, Lerasle, Lugosi and Oliveira \cite{dllo} showed that over all distributions with a finite variance no single estimator has sub-Gaussian errors for a wide range of levels, and this is why our estimator depends on \(\delta\), through \(Q\). Minsker \cite{minsker22,minsker23} obtains nearly optimal constants with modified median-of-means estimators. A parameter and the variance are estimated jointly by Li, Liu, Sun and Xu \cite{llsx}, under a finite moment of an order above two, and Combettes and M\"uller \cite{cm} study general convex problems with a location and a scale. For trimmed means see Oliveira, Orenstein and Rico \cite{trim}, and for deviation bounds combined with asymptotic efficiency Minsker and Ndaoud \cite{mn}.

\emph{Several means.} If a bound on the covariance matrix is known, one can use the estimators of Catoni and Giulini \cite{cg17,cg} and of Gupta, Hopkins and Price \cite{ghp}. Our averaging over directions is related to that in \cite{cg17,cg} and in Chugg, Wang and Ramdas \cite{sphere}. For an unknown covariance matrix and a small fixed dimension, Lee \cite{toolbox} announces an estimator with the sharp constant, in joint work with Mathashery, Valiant and Wang. Lee and Valiant \cite{lvhd} treat high-dimensional problems in which the trace of the covariance matrix dominates the error.

\emph{Intervals.} Hammouda, Minsker and Ndaoud \cite{interval} study when an interval of sub-Gaussian length can be computed with an unknown variance. Ramdas and Martinez-Taboada \cite{rmt} and Rana et al.\ \cite{rana} construct intervals from a known bound on a moment. Our condition bounds instead the share of the variance that comes from rare large values.

\emph{The earlier version.} Version 5 of this paper \cite{public} has larger multipliers, for example 1.4402 where we now have 1.3117, and it uses a procedure in two steps for several means. The present Theorem~\ref{thm:region} corrects Theorem~3 of version 5, which did not say that the pairs must be formed without looking at the values. Version 5 also treats a growing dimension: as \(L\to\infty\), the best multiplier over all estimators tends to one if and only if \(d=o(L)\) and \(L=o(N)\). This result is not repeated here.

\section{Main results}\label{sec:results}

\subsection{The estimator}\label{sec:joint}

Let \(X_1,\dots,X_N\) be observations in \(\R^d\), \(d\ge1\), and let \(0<Q<N\). The estimator \(\widehat\mu\) is the first component of the pair \((\widehat\mu,\widehat s)\) that minimizes the convex function
\begin{equation}\label{eq:joint}
 F(\theta,s)=\sum_{i=1}^N\sqrt{s^2+2\|X_i-\theta\|^2}-(N-Q)s,\qquad \theta\in\R^d,\quad s\ge0,
\end{equation}
where \(\|\cdot\|\) is the Euclidean norm. The minimizer is unique (Lemma~\ref{lem:unique}), and we call \(\widehat s\) the \emph{fitted scale}. If \(\widehat s>0\), the first-order conditions are
\begin{equation}\label{eq:jointweights}
 W_i=\frac{\widehat s}{\sqrt{\widehat s^2+2\|X_i-\widehat\mu\|^2}},\qquad
 \sum_i(1-W_i)=Q,\qquad \widehat\mu=\frac{\sum_iW_iX_i}{N-Q}.
\end{equation}
If \(\widehat s=0\), then \(\widehat\mu\) is one of the observed values. For \(d=1\) this is Sun's estimator in another parametrization.\footnote{In the notation of \cite[equation (2.5)]{sun} we have \(s=\sqrt{2N}\,v/z\) and \(Q=az^2\). The scale \(s=0\) is added by continuity.} To compute the minimizer we alternate between the weighted mean in \eqref{eq:jointweights} and Newton steps for the scale. Combettes and M\"uller \cite{cm} give algorithms for a general class of such problems.

We choose \(Q\) in advance. It depends on \(\delta\), on \(d\) and, for small samples, on \(N\), but not on the data.

\subsection{One mean}\label{sec:mult}

For one mean we take
\begin{equation}\label{eq:Q}
 Q=\min\{0.45L,\;L/3+0.35\} ,
\end{equation}
that is, \(Q=L/3+0.35\) unless \(\delta>e^{-3}\). This does not depend on \(N\), and for small \(\delta\) it is close to \(L/3\), the total weight that the estimator of Lee and Valiant \cite{lv} is designed to remove.

\begin{theorem}\label{thm:sun}
Let \(X_1,\dots,X_N\) be independent real observations with a common distribution that has mean \(\mu\) and variance \(\sigma^2<\infty\), and let \(\widehat\mu\) be the estimator from \eqref{eq:joint} with \(d=1\) and \(Q\) from \eqref{eq:Q}.

(i) For every \(N\) and \(\delta\) in Table~\ref{tab:scalar} and the corresponding \(K\),
\[
 \Pp\{|\widehat\mu-\mu|> K\sigma\sqrt{2L/N}\}\le\delta .
\]

(ii) As \(L\to\infty\) and \(L/N\to0\), the same inequality holds with \(K=1+o(1)\), uniformly over all distributions with a finite variance.
\end{theorem}

\begin{table}[htbp]\centering
\caption{Multipliers \(K\) for one mean, for samples of size \(N\) and five levels \(\delta\).}\label{tab:scalar}
\begin{tabular}{rrrrrr}\toprule
&\multicolumn{5}{c}{\(\delta\)}\\\cmidrule(l){2-6}
\(N\)&0.05&0.01&0.001&0.0001&\(10^{-6}\)\\\midrule
100 & 1.3615 & 1.2774 & 1.2303 & 1.2193 & 1.2320\\
200 & 1.3356 & 1.2440 & 1.1861 & 1.1631 & 1.1465\\
500 & 1.3206 & 1.2251 & 1.1617 & 1.1328 & 1.1031\\
2{,}000 & 1.3132 & 1.2159 & 1.1501 & 1.1185 & 1.0831\\
5{,}000 & 1.3117 & 1.2146 & 1.1478 & 1.1156 & 1.0794\\
20{,}000 & 1.3110 & 1.2137 & 1.1467 & 1.1141 & 1.0775\\
50{,}000 & 1.3109 & 1.2135 & 1.1465 & 1.1140 & 1.0771\\
\bottomrule\end{tabular}
\end{table}

The entries are proved with computer assistance (Section~\ref{sec:computer}), and we call them \emph{certified} multipliers. From \(N=500\) on they depend only weakly on \(N\), because the factor \(1/\sqrt N\) is already contained in the bound. The gain over the average grows when \(\delta\) decreases: at \(N=5{,}000\) the bound is 28\% below Chebyshev's for \(\delta=0.05\), and less than a seventh of it for \(\delta=0.001\). The limit in (ii) cannot be improved, even for Gaussian data (Lemma~\ref{lem:gauss}).

If \(N\) is not in the table, one can discard observations, chosen without looking at their values, until the next smaller sample size is reached. If \(\delta\) is not in the table, one can use the next smaller level.

\subsection{Several means}\label{sec:vecresults}

Now let \(X_1,\dots,X_N\) be independent random vectors in \(\R^d\), \(d\ge2\), with common mean \(\mu\) but possibly different distributions. We assume that \(\Cov(X_i)\preceq\sigma^2I\) for some \(\sigma\), which means that \(u^\top X_i\) has variance at most \(\sigma^2\) for every unit vector \(u\). If all covariance matrices are equal to \(\Sigma\), the smallest such \(\sigma^2\) is the largest eigenvalue of \(\Sigma\). We measure the error by the Euclidean norm. Since
\begin{equation}\label{eq:linear}
 |a^\top(\widehat\mu-\mu)|\le\|a\|\,\|\widehat\mu-\mu\|\qquad\text{for every }a\in\R^d,
\end{equation}
this gives bounds for all linear combinations \(a^\top\mu\) at once.

For several means and the sample sizes in Table~\ref{tab:vec} we take
\begin{equation}\label{eq:Qd}
 Q=\max\bigl\{c_N\sqrt{dL},\ 0.38L\bigr\},\qquad c_{500}=0.8,\quad c_{2000}=0.9,\quad c_N=1\ \text{for }N\ge5000,
\end{equation}
rounded to two decimals. The best \(Q\) would depend on the unknown covariance matrix, because \(\|X_i-\mu\|^2\) has mean \(d\sigma^2\) if \(\Sigma=\sigma^2I\) and only \(\sigma^2\) if the observations vary in one direction. The rule \eqref{eq:Qd} is a compromise between such cases, which we found by a numerical search.

\begin{theorem}\label{thm:vector}
Let \(X_1,\dots,X_N\) be independent observations in \(\R^d\) with common mean \(\mu\) and covariance matrices \(\Cov(X_i)\preceq\sigma^2I\), and let \(\widehat\mu\) be the estimator from \eqref{eq:joint}.

(i) For every \(d,N,\delta\) in Table~\ref{tab:vec} with finite \(N\), with \(Q\) from \eqref{eq:Qd} and the corresponding \(K\),
\[
 \Pp\{\|\widehat\mu-\mu\|>K\sigma\sqrt{2L/N}\}\le\delta .
\]

(ii) Fix \(d\) and \(\delta\) from the table and let \(Q=\max\{\sqrt{dL},0.38L\}\), with or without rounding to two decimals. For every \(K\) larger than the entry in the row \(N=\infty\) the inequality holds for all sufficiently large \(N\), uniformly over all distributions as above.
\end{theorem}

\begin{table}[htbp]\centering
\caption{Multipliers \(K\) of the estimator \eqref{eq:joint} for \(d\) means. This is a part of Table~\ref{tab:vec} in Section~\ref{sec:vecproof}, which contains all entries of Theorem~\ref{thm:vector}. The columns \(N=\infty\) are explained in part (ii).}\label{tab:vecshort}
\begin{tabular}{r@{\hspace{16pt}}rrr@{\hspace{16pt}}rrr@{\hspace{16pt}}rrr}\toprule
&\multicolumn{3}{c}{\(\delta=0.05\)}&\multicolumn{3}{c}{\(\delta=0.01\)}&\multicolumn{3}{c}{\(\delta=0.001\)}\\
\(d\)&500&5{,}000&\(\infty\)&500&5{,}000&\(\infty\)&500&5{,}000&\(\infty\)\\\midrule
2 & 1.656 & 1.598 & 1.580 & 1.523 & 1.445 & 1.427 & 1.405 & 1.339 & 1.320\\
3 & 1.842 & 1.779 & 1.762 & 1.666 & 1.595 & 1.577 & 1.548 & 1.461 & 1.442\\
5 & 2.151 & 2.070 & 2.053 & 1.925 & 1.833 & 1.814 & 1.764 & 1.659 & 1.640\\
10 & 2.739 & 2.624 & 2.606 & 2.421 & 2.292 & 2.271 & 2.190 & 2.043 & 2.020\\
20 & 3.664 & 3.459 & 3.439 & 3.186 & 2.975 & 2.951 & 2.849 & 2.615 & 2.590\\
50 & 5.895 & 5.426 & 5.387 & 5.071 & 4.578 & 4.537 & 4.454 & 3.946 & 3.903\\
\bottomrule\end{tabular}
\end{table}

Table~\ref{tab:vecshort} shows some of the multipliers. The complete table covers the dimensions 2, 3, 5, 10, 20 and 50, sample sizes from 500 to 50{,}000 and levels from 0.05 to \(10^{-6}\). For five means, \(N=5{,}000\) and \(\delta=0.001\), our bound is larger by a factor of 1.36 than the corresponding bound for the average of Gaussian observations with covariance matrix \(\sigma^2I\). The bound depends on the covariance matrices only through \(\sigma^2\); in Section~\ref{sec:choice} we compare it with a bound that contains the trace.

While the multiplier for one mean tends to one as \(\delta\to0\) and \(L/N\to0\), our estimator for several means has the following limiting constants.

\begin{proposition}\label{prop:smallrisk}
For each pair \((d,q)\) in the following table there are numbers \(L_0\) and \(\varepsilon_0>0\) such that the estimator \eqref{eq:joint} with \(Q=qL\) satisfies
\[
 \Pp\{\|\widehat\mu-\mu\|>K\sigma\sqrt{2L/N}\}\le e^{-L}
\]
whenever \(L\ge L_0\) and \(L/N\le\varepsilon_0\), for all independent observations with common mean and covariance matrices bounded by \(\sigma^2I\).
\begin{center}
\begin{tabular}{lrrrrrr}\toprule
\(d\)&2&3&5&10&20&50\\
\(q\)&0.41&0.45&0.52&0.67&0.85&1.05\\
\(K\)&1.033&1.053&1.083&1.138&1.215&1.356\\\bottomrule
\end{tabular}
\end{center}
\end{proposition}

These constants are close to one for small \(d\), but another estimator reaches the constant one in the limit for every fixed \(d\) \cite{public}.

\subsection{Confidence intervals}\label{sec:intervals}

To obtain confidence intervals we need an upper bound for \(\sigma\) that holds with high probability. We compute it from differences of pairs of observations, which do not involve the mean. Since a sample can miss the part of the variance that comes from rare large values, we have to assume that this part is limited.

Let the observations be independent with a common distribution, and let \(\sigma^2\) be the largest eigenvalue of its covariance matrix \(\Sigma\). For two independent observations \(X\) and \(X'\) the vector \(\Delta=(X-X')/\sqrt2\) has mean zero and covariance matrix \(\Sigma\). We suppose that for some unit vector \(u\) with \(u^\top\Sigma u=\sigma^2\)
\begin{equation}\label{tail}
          \E\bigl((u^\top \Delta)^2-\tau\sigma^2\bigr)_+\le\vartheta\sigma^2,
\end{equation}
where \(z_+=\max(z,0)\) and the constants \(\tau>0\) and \(0\le\vartheta<1\) are fixed in advance. In words, truncating the squared difference at \(\tau\) times the variance removes at most a fraction \(\vartheta\) of the variance. The vector \(u\) need not be known. The condition restricts the shape of the tail but not its size, since it does not change if all observations are multiplied by a constant, and it allows heavy tails. For example, a Student variable with \(5/2\) degrees of freedom has no third moment, but it satisfies \eqref{tail} with \(\tau=25\) and \(\vartheta=0.35\) (Section~\ref{sec:student}).

The upper bound for \(\sigma^2\) is computed in three steps. First, we form \(n_2\) disjoint pairs of observations without looking at their values, for example from observations that were drawn one after the other, and compute the scaled differences \(\Delta_1,\dots,\Delta_{n_2}\) of these pairs.

Second, we delete \(j\) of the pairs, because a few very long differences would make the estimate large. The number \(j\) is fixed in advance, but the pairs may be chosen after looking at them, for example those with the longest differences. Let
\begin{equation}\label{eq:B}
      \widehat V=\lmax\Bigl(\frac1{n_2}\sum_{i\text{ kept}}\Delta_i\Delta_i^\top\Bigr),
\end{equation}
where \(\lmax\) denotes the largest eigenvalue. The denominator remains \(n_2\).

Third, we divide \(\widehat V\) by a factor \(f\) that depends only on the constants. Let \(\alpha\) be the level for this step, let \(p=(1-\vartheta)/\tau\), and suppose that \(p<1\). We choose in advance a number \(x\) with
\begin{equation}\label{eq:kl}
 \frac j{n_2}<x<p,\qquad n_2\,\mathrm{kl}(x,p)\ge\log\frac1\alpha,\qquad
 \mathrm{kl}(x,p)=x\log\frac xp+(1-x)\log\frac{1-x}{1-p},
\end{equation}
where \(\mathrm{kl}(x,p)\) is the Kullback--Leibler divergence between the Bernoulli distributions with parameters \(x\) and \(p\), and put \(f=\tau(x-j/n_2)\). Then \(\sigma^2\le\widehat V/f\) with probability at least \(1-\alpha\). If there is no such \(x\), the sample is too small for this method.

\begin{theorem}\label{thm:region}
Suppose that the observations are independent with a common distribution and that \eqref{tail} holds. Let \(\widehat\mu\) be the estimator of Theorem~\ref{thm:vector} at the level \(\delta\), with its multiplier \(K\). With probability at least \(1-\delta-\alpha\),
\[
 |a^\top(\widehat\mu-\mu)|\le\|a\|\,K\sqrt{\frac{\widehat V}f\cdot\frac{2L}N}\qquad\text{for every }a\in\R^d .
\]
The same holds for one mean with Theorem~\ref{thm:sun}, and for the separate estimates of Proposition~\ref{prop:coord} with \(K\) from \eqref{eq:coordbound}.
\end{theorem}

For example, let \(\tau=20\), \(\vartheta=0.15\), \(n_2=7{,}500\), \(j=5\) and \(\alpha=0.0002\). The largest admissible \(x\) then gives \(f\approx0.6515\), and the unknown \(\sigma\) is replaced by \(\sqrt{\widehat V/f}=1.24\sqrt{\widehat V}\).

If the coordinates have different units, one can divide the \(j\)th coordinate by a number \(s_j>0\), apply the theorem to the rescaled observations and multiply the \(j\)th coordinate of the estimate by \(s_j\). The bound then holds with \(\|a\|\) replaced by \((\sum_js_j^2a_j^2)^{1/2}\), where \eqref{tail} and \(\widehat V\) refer to the rescaled observations. The numbers \(s_j\) are fixed in advance or computed from additional observations, which are not used for anything else and not counted in \(N\).

\section{Comparisons}\label{sec:compare}

\subsection{Joint or separate estimates}\label{sec:choice}

A simpler method for several means is to estimate each coordinate separately by the estimator for one mean at the level \(\delta/d\), so that \(L\) in \eqref{eq:Q} is replaced by \(\log(d/\delta)\). Sun \cite[Proposition~6.1]{sun} treats several means in this way, with an unspecified constant. The next proposition gives the corresponding bound.

\begin{proposition}\label{prop:coord}
Let the observations be independent with a common distribution, let \(\Sigma\) be its covariance matrix with diagonal entries \(\sigma_1^2,\dots,\sigma_d^2\), and let \(\sigma^2\) be the largest eigenvalue of \(\Sigma\). Let \(K_1\) be a multiplier for the estimator of one mean with \(N\) observations at the level \(\delta/d\), and let \(\widehat\mu\) consist of the \(d\) coordinate estimates at this level. With probability at least \(1-\delta\),
\begin{equation}\label{eq:coordj}
 |\widehat\mu_j-\mu_j|\le K_1\sigma_j\sqrt{\frac{2\log(d/\delta)}N}\qquad\text{for all }j,
\end{equation}
and therefore
\begin{equation}\label{eq:coordbound}
 \|\widehat\mu-\mu\|\le K_1\sqrt{\frac{2\log(d/\delta)\,\tr\Sigma}N}\le K\sigma\sqrt{\frac{2L}N},\qquad
 K=K_1\sqrt{\frac{d\log(d/\delta)}L} .
\end{equation}
\end{proposition}
\begin{proof}
By the choice of \(K_1\) each inequality in \eqref{eq:coordj} fails with probability at most \(\delta/d\), so all hold together with probability at least \(1-\delta\). We add their squares and use \(\sum_j\sigma_j^2=\tr\Sigma\le d\sigma^2\).
\end{proof}

Table~\ref{tab:both} compares this multiplier with that of the joint estimator \eqref{eq:joint} at the level \(\delta=0.001\). The separate estimates have the larger multiplier for all \(d\), \(N\), \(\delta\) of Table~\ref{tab:vec} with finite \(N\), by a factor between 1.19 and 2.72.

\begin{table}[htbp]\centering
\caption{Certified multipliers of the joint and the separate estimates at \(\delta=0.001\). For \(N=5{,}000\) the last column gives the value of \(\tr\Sigma/\sigma^2\) below which the separate estimates have the smaller bound.}\label{tab:both}
\begin{tabular}{rrrrrrrc}\toprule
&\multicolumn{2}{c}{\(N=500\)}&\multicolumn{2}{c}{\(N=5{,}000\)}&\multicolumn{2}{c}{\(N=50{,}000\)}&separate better\\
\(d\)&joint&separate&joint&separate&joint&separate&if \(\tr\Sigma/\sigma^2\) is below\\\midrule
2 & 1.405 & 1.707 & 1.339 & 1.685 & 1.322 & 1.683 & 1.26\\
3 & 1.548 & 2.135 & 1.461 & 2.112 & 1.444 & 2.109 & 1.43\\
5 & 1.764 & 2.833 & 1.659 & 2.793 & 1.641 & 2.789 & 1.76\\
10 & 2.190 & 4.137 & 2.043 & 4.073 & 2.022 & 4.068 & 2.51\\
20 & 2.849 & 6.031 & 2.615 & 5.933 & 2.592 & 5.923 & 3.88\\
50 & 4.454 & 9.902 & 3.946 & 9.729 & 3.906 & 9.712 & 8.22\\
\bottomrule\end{tabular}
\end{table}

The order can be reversed if most of the variance lies in a few directions, because the first bound in \eqref{eq:coordbound} contains the trace of \(\Sigma\), while Theorem~\ref{thm:vector} depends only on its largest eigenvalue. The separate estimates have the smaller bound if
\[
 \frac{\tr\Sigma}{\sigma^2}<\Bigl(\frac K{K_1}\Bigr)^2\frac L{\log(d/\delta)} ,
\]
where \(K\) is the multiplier from Table~\ref{tab:vec}. The last column of Table~\ref{tab:both} contains examples of the right side.

Thus, if only a few combinations \(a^\top\mu\) matter, one should use the estimator for one mean for each of them, with \(\delta\) divided by their number. Otherwise the joint estimator is preferable, unless \(\tr\Sigma/\sigma^2\) is known to be below the right side of the last display. The choice has to be made before the data are seen.

For the average of the observations, Chebyshev's inequality and \(\tr\Sigma\le d\sigma^2\) give only the bound \(\sigma\sqrt{d/(\delta N)}\), which is larger than that of Theorem~\ref{thm:vector} by a factor of at least 1.56 in all cases of Table~\ref{tab:vec}.

\subsection{Lower bounds and particular distributions}\label{sec:sharp}

Even for Gaussian data the multiplier has to grow with the dimension.

\begin{lemma}\label{lem:gauss}
Let \(q_d(L)\) be the upper \(e^{-L}\)-quantile of the chi-square distribution with \(d\) degrees of freedom, and let \(\sigma>0\). If an estimator satisfies
\[
 \Pp\{\|\widehat\mu-\mu\|>K\sigma\sqrt{2L/N}\}\le e^{-L}
\]
for all distributions on \(\R^d\) with covariance matrix \(\sigma^2I_d\), then \(K\ge\sqrt{q_d(L)/(2L)}\).
\end{lemma}
\begin{proof}
It suffices to consider \(N\) observations from \(\N(\mu,\sigma^2I_d)\) with arbitrary \(\mu\). We compare the estimator with a Bayes estimator, whose error distribution is known. Give \(\mu\) the prior \(\N(0,\varsigma^2I_d)\). The posterior distribution is Gaussian with covariance matrix \((N/\sigma^2+\varsigma^{-2})^{-1}I_d\), which does not depend on the sample. By Anderson's inequality it assigns the highest probability among all balls of a given radius to the ball centred at its mean. Hence, on average over the prior, the error of any estimator, possibly randomized, exceeds a given radius at least as often as the error of the posterior mean. The squared error of the posterior mean is \((N/\sigma^2+\varsigma^{-2})^{-1}\) times a chi-square variable with \(d\) degrees of freedom. If the error probability is at most \(e^{-L}\) for every \(\mu\), the radius is therefore at least \((N/\sigma^2+\varsigma^{-2})^{-1/2}\sqrt{q_d(L)}\). Letting \(\varsigma\to\infty\) gives the claim.
\end{proof}

If \(d=1\), the quantile is \((2+o(1))L\) as \(L\to\infty\), so the lower bound tends to one, as stated after Theorem~\ref{thm:sun}. If \(d\ge2\), there is a gap between the lower bound and the multipliers of Theorem~\ref{thm:vector} (Table~\ref{tab:needed}), and the best multipliers lie between the two. To see what the estimator \eqref{eq:joint} itself requires, we computed the smallest \(K\) that is valid for particular distributions. Table~\ref{tab:needed} shows the largest values that we found at \(N=5{,}000\) in two families. In the \emph{two-point} family the observations lie on a line and take two values, as in the example of the introduction, so that the distribution of the error follows from a binomial distribution. In the second family rare \emph{jumps along the axes}, always in the positive direction, occur independently in the coordinates, and we simulated the errors. The certified multipliers are 1.36 to 1.52 times the largest of the other three values in a row.

\begin{table}[htbp]\centering
\caption{Certified multipliers and multipliers needed for particular distributions at \(N=5{,}000\). The last column is the lower bound \(\sqrt{q_d(L)/(2L)}\) of Lemma~\ref{lem:gauss} for every estimator, which the average attains for Gaussian data. The two columns before it concern the estimator \eqref{eq:joint}. The maxima in the two families were computed on a grid of 5,000 probabilities and of ten jump rates.}\label{tab:needed}
\begin{tabular}{rrrrrr}\toprule
\(d\)&\(\delta\)&certified&two-point&jumps along the axes&lower bound\\\midrule
2&0.05&1.598&1.059&1.02&1.000\\
5&0.05&2.070&1.218&1.33&1.359\\
5&0.001&1.659&1.136&1.21&1.219\\
20&0.05&3.459&1.525&2.27&2.290\\
\bottomrule\end{tabular}
\end{table}

The multipliers cover the worst distribution. For a fixed distribution with a finite fourth moment the estimator is asymptotically as accurate as the average \(\bar X\).

\begin{proposition}\label{prop:fixed}
Let the observations be independent with a common distribution that has a finite fourth moment, and fix \(d\ge1\) and \(Q\). Then \(\E\|\widehat\mu-\bar X\|^2=O(N^{-3/2})\) as \(N\to\infty\).
\end{proposition}
\begin{proof}
If \(\widehat s>0\), then \(\widehat\mu=\sum_iW_iX_i/(N-Q)\) with weights \(W_i\in[0,1]\) that satisfy \(\sum_i(1-W_i)=Q\). Subtracting \(\bar X\) and using \(\sum_i(X_i-\bar X)=0\), we get
\[
 \widehat\mu-\bar X=\frac{\sum_iW_i(X_i-\bar X)}{N-Q}=-\frac{\sum_i(1-W_i)(X_i-\bar X)}{N-Q}.
\]
By H\"older's inequality with exponents \(4/3\) and 4, and since \((1-W_i)^{4/3}\le1-W_i\),
\begin{equation}\label{eq:holder}
 \|\widehat\mu-\bar X\|\le\frac{Q^{3/4}}{N-Q}\Bigl(\sum_i\|X_i-\bar X\|^4\Bigr)^{1/4}.
\end{equation}
If \(\widehat s=0\), then \(\widehat\mu\) is an observed value of some multiplicity \(l\), and \(l\ge N-Q\) by Lemma~\ref{lem:unique}. We give each of these \(l\) observations the weight \((N-Q)/l\) and all others the weight zero. The two relations for the weights remain true, and \eqref{eq:holder} follows in the same way.

The sum in \eqref{eq:holder} has expectation \(O(N)\). By Jensen's inequality the expectation of its square root is \(O(N^{1/2})\), and therefore
\[
 \E\|\widehat\mu-\bar X\|^2\le\frac{Q^{3/2}}{(N-Q)^2}\,O(N^{1/2})=O(N^{-3/2}). \qedhere
\]
\end{proof}

Thus, for fixed \(\delta\), the root mean square distance between the estimate and the average is at most of order \(N^{-3/4}\), while the error of the average is of order \(N^{-1/2}\). In this sense the estimator is asymptotically as efficient as the average, and so are separate estimates of the coordinates, since each of them is the estimator \eqref{eq:joint} with \(d=1\). Minsker and Ndaoud \cite{mn} study this question for an estimator built from self-normalized sums.

\section{Numerical example: retail invoices}\label{sec:invoices}

\subsection{The mean invoice}\label{app:data}

The data \cite{uci} contain the orders of an online retailer, of which we use the months from December 2010 to November 2011. The amount of an invoice is the sum of its lines with a positive quantity and a positive price, and invoices that match a line of a cancellation are removed. The exact rules are in the accompanying package. This leaves 18,873 invoices with mean \pounds520.18 and standard deviation \pounds1,174.07. We treat them as the population and draw from it with replacement, so that the true mean is known.

Theorem~\ref{thm:sun} covers the worst distribution with this standard deviation. To find the errors for the invoices themselves and to compare estimators, we drew 100,000 samples of each size and applied seven estimators to the same samples. The first three are the average, the median of the averages of \(2\lceil L\rceil+1\) blocks (median of means), and Catoni's estimator \cite{catoni} with the sample standard deviation in place of the known one. Then there are two trimmed averages, one without the largest and the smallest 1\% of the sample and one without its two extreme values. The last two are Estimator~1 of Lee and Valiant \cite{lv} and the estimator \eqref{eq:joint}.

Table~\ref{tab:shop} gives the error that each estimator exceeds with probability \(\delta\). The estimator \eqref{eq:joint} and that of Lee and Valiant have nearly the same errors, and no other estimator in the table is better than these two by more than the simulation error. The gain over the average is about 17\% for the smallest sample and the smallest level, but it almost disappears for large samples, since the average of so many invoices is close to Gaussian. Trimming 1\% at each end is much worse, because the large invoices contribute much to the mean. The certified bounds in the last column are between 1.3 and 1.8 times the errors of \eqref{eq:joint}, because they cover all distributions with this variance.

\begin{table}[htbp]\centering
\caption{The error in pounds that is exceeded with probability \(\delta\), for samples of \(N\) invoices, estimated from 100,000 samples. The simulation error is about 1\% at \(\delta=0.05\) and up to 4\% at \(\delta=0.001\). The last column is the bound of Theorem~\ref{thm:sun}, rounded up.}\label{tab:shop}
\setlength{\tabcolsep}{4.5pt}\small
\begin{tabular}{rrrrrrrrrr}\toprule
&&&median&&1\%&extremes&Lee and&estimator&Theorem~\ref{thm:sun},\\
\(N\)&\(\delta\)&average&of means&Catoni&trimmed&removed&Valiant&\eqref{eq:joint}&all distributions\\\midrule
2{,}000 & 0.05 & 51.4 & 58.7 & 49.6 & 102.9 & 50.9 & 48.9 & 49.0 & 84.4\\
 & 0.01 & 70.2 & 76.1 & 64.7 & 112.2 & 64.0 & 62.9 & 62.5 & 96.9\\
 & 0.001 & 94.5 & 94.9 & 82.7 & 122.2 & 80.0 & 78.6 & 78.1 & 112.3\\
\addlinespace[3pt]
5{,}000 & 0.05 & 32.5 & 38.4 & 31.9 & 94.7 & 32.8 & 31.7 & 31.7 & 53.4\\
 & 0.01 & 43.1 & 50.3 & 41.6 & 100.9 & 42.1 & 41.2 & 41.2 & 61.3\\
 & 0.001 & 55.9 & 63.7 & 52.0 & 107.0 & 52.3 & 52.1 & 51.3 & 70.9\\
\addlinespace[3pt]
20{,}000 & 0.05 & 16.3 & 19.6 & 16.2 & 87.1 & 16.7 & 16.2 & 16.2 & 26.7\\
 & 0.01 & 21.4 & 26.2 & 21.1 & 90.4 & 21.6 & 21.1 & 21.2 & 30.6\\
 & 0.001 & 27.6 & 33.4 & 27.0 & 93.8 & 27.5 & 27.1 & 27.1 & 35.4\\
\bottomrule\end{tabular}
\end{table}

\subsection{Comparing two groups of six months}\label{sec:months}

We now compare the twelve months. We exclude the invoices above \pounds5,000, because with them the condition \eqref{tail} would need much larger constants, and 18,714 invoices remain. An observation is a vector of twelve invoices, one from each month, drawn independently, and a sample has 15,000 such vectors. We rank the months by their sample averages and estimate the difference between the mean of the upper six months and the mean of the lower six. The target is the difference of the population means for the groups selected by the sample. Since the groups depend on the data, the interval has to be valid for all choices at once. The total error probability is 0.001, of which we use the level 0.0008 for the mean and 0.0002 for the variance.

The constants for the variance are those of the example after Theorem~\ref{thm:region}, with 7,500 pairs of which five are deleted. Since the population is known, we can check \eqref{tail}. The months are drawn independently, so the covariance matrix is diagonal, and it is enough to compute for each month the fraction of the variance that is lost by truncation at \(\tau=20\) times the variance. The largest value is about 0.0918, while we allow \(\vartheta=0.15\).

\emph{All comparisons.} Theorem~\ref{thm:region} allows every linear combination \(a^\top\mu\) of the twelve means. For a difference of two groups \(\|a\|=1/\sqrt3\). The case \(d=12\) and \(\delta=0.0008\) is not in Table~\ref{tab:vec}, but it is proved in the same way (Section~\ref{sec:vecproof}): with \(Q=9.25\) the inequality of Theorem~\ref{thm:vector}(i) holds for \(K=2.136\), at \(N=14{,}000\) and at \(N=15{,}000\). Separate estimates would give a larger bound, because the trace of \(\Sigma\) is 9.4 times its largest eigenvalue.

\emph{Six months against six.} If only such comparisons matter, a shorter interval is possible. There are \(\binom{12}6/2=462\) splits into two groups of six, up to the sign of the difference. We treat the selected difference as one variable at the level \(0.0008/462\) and use the estimator for one mean. Since the months are drawn independently, its variance is \(\sum_j\sigma_j^2/36\) for every split, where \(\sigma_j^2\) is the variance of the \(j\)th month. We bound each \(\sigma_j^2\) at the level \(0.0002/12\) as in the first part of the proof of Theorem~\ref{thm:region}, after deleting the five largest squares in this coordinate. This requires \eqref{tail} for every month.

\begin{table}[htbp]\centering
\caption{Intervals in pounds for the difference between the upper and the lower six months, for invoices up to \pounds5,000. The intervals belong to the first of 200 samples. The median half-width is taken over all 200, with the groups selected again in every sample. For the six months with the largest population means the difference is 53.38.}\label{tab:months}
\begin{tabular}{lccccc}\toprule
&level for&multiplier&factor&first&median\\
comparisons&the mean&\(K\)&\(f\)&interval&half-width\\\midrule
all&0.0008&2.136&0.6515&[25.39, 83.52]&29.45\\
six against six&0.0008/462&1.0807&0.6273&[36.58, 72.37]&17.82\\\bottomrule
\end{tabular}
\end{table}

In all 200 samples the intervals cover their targets, as one expects at the level 0.001, and exclude zero (Table~\ref{tab:months}). The freedom to make any comparison, instead of one of the 462 splits, increases the half-width from about \pounds18 to about \pounds29. All choices, including the limit of \pounds5,000 and the method for the 462 splits, were made with knowledge of the whole file and fixed on an earlier run with other random numbers. In an application they have to be fixed before the sample is seen.

\section{The minimizer}\label{sec:exist}

The next lemma holds in every dimension. It also says when the fitted scale is zero, which can happen only if all but at most \(Q\) of the observations coincide.

\begin{lemma}\label{lem:unique}
Let \(0<Q<N\) and \(X_1,\dots,X_N\in\R^d\), \(d\ge1\). The function \(F\) in \eqref{eq:joint} has exactly one minimizer on \(\R^d\times[0,\infty)\), and it is a continuous function of the data. For an observed value \(x\) of multiplicity \(l\) put \(b_0=\sum_{X_i\ne x}(X_i-x)/\|X_i-x\|\). The point \((x,0)\) is the minimizer if and only if \(\|b_0\|^2+(N-Q)^2\le l^2\).
\end{lemma}
\begin{proof}
\emph{Existence.} Each square root in \(F\) is the norm of the vector \((s,\sqrt2(X_i-\theta))\in\R^{d+1}\), which is an affine function of \((\theta,s)\). Hence \(F\) is convex. By the triangle inequality this norm is at least \(\sqrt{s^2+2\|\theta\|^2}-\sqrt2\|X_i\|\). Since \(s\le\sqrt{s^2+2\|\theta\|^2}\), we get
\begin{align*}
 F(\theta,s)&\ge N\sqrt{s^2+2\|\theta\|^2}-(N-Q)s-\sqrt2\sum_i\|X_i\|\\
 &\ge Q\sqrt{s^2+2\|\theta\|^2}-\sqrt2\sum_i\|X_i\| .
\end{align*}
Therefore \(F\) tends to infinity at infinity, and a minimum exists.

\emph{Uniqueness.} If all observations equal \(x\), then \(F(\theta,s)\ge Ns-(N-Q)s=Qs\ge0\), with equality only for \(s=0\) and \(\theta=x\). Suppose now that at least two observations differ and that \((\theta_1,s_1)\ne(\theta_2,s_2)\) are both minimizers. By convexity \(F\) is constant on the segment between them.

If \(s_1=s_2=0\), the segment contains a point \((\theta,0)\) with \(\theta\) different from all observations. There every square root has derivative zero in \(s\), so the right derivative of \(F\) in \(s\) is \(-(N-Q)<0\). This contradicts minimality.

Otherwise the interior of the segment consists of minimizers with positive scale, and we may assume \(s_1,s_2>0\). A sum of convex functions and a linear function is constant on the segment only if each of the convex functions is affine there. The Euclidean norm is affine between two vectors only if one of them is a nonnegative multiple of the other. For the \(i\)th term the first coordinates \(s_1\) and \(s_2\) show that the factor is \(r=s_2/s_1\), the same for all \(i\), and therefore \(X_i-\theta_2=r(X_i-\theta_1)\) for all \(i\). Subtracting this relation for two different observations gives \(r=1\). Then \(s_1=s_2\) and \(\theta_1=\theta_2\), a contradiction.

\emph{Continuity.} Let the data converge. The lower bound for \(F\) shows that the minimizers stay in a bounded set. Every limit point of them minimizes the limiting function, and is therefore its unique minimizer.

\emph{The condition for scale zero.} Use the coordinates \((\sqrt2\theta,s)\). At \((\sqrt2x,0)\) the terms with \(X_i\ne x\) and the linear term are differentiable, and their gradients add up to \((-b_0,-(N-Q))\). The subdifferential of the remaining \(l\) norms is the ball of radius \(l\) in \(\R^{d+1}\). On the half-space \(s\ge0\) the point is optimal if and only if this ball contains a point whose first \(d\) coordinates form the vector \(b_0\) and whose last coordinate is at least \(N-Q\). Such a point exists exactly when \mbox{\(\|b_0\|^2+(N-Q)^2\le l^2\)}.
\end{proof}

If \(\widehat s=0\), then \(\widehat\mu\) is one of the observed values, because at every other point \((\theta,0)\) the right derivative of \(F\) in \(s\) is negative, as we saw in the proof. For example, take the distribution with two values from the introduction, with \(N=5{,}000\) and \(\delta=0.001\), so that \(Q\approx2.65\), and suppose that the value \(b\) occurs once or twice in the sample. Then the lemma gives \(\widehat s=0\) and \(\widehat\mu=0\). The error of the estimate is the mean itself, \(0.00045\,\sigma\), while the average has an error of about \(0.447\,\sigma\) or more.

\section{Proof for one mean}\label{sec:scalar}

In this section \(d=1\) and \(Q\) is given by \eqref{eq:Q}.

\subsection{Outline}\label{sec:scalaridea}

We outline the proof of part (i). Let
\begin{equation}\label{eq:rho}
 \varrho=K\sqrt{2L/N},
\end{equation}
so that \(\varrho\sigma\) is the claimed error bound. We bound the probability that the estimate is too large, \(\widehat\mu>\theta_0\) with \(\theta_0=\mu+\varrho\sigma\). The other case follows by changing the signs of the observations.

Since \(\widehat\mu\) is defined only implicitly, we first replace the event \(\widehat\mu>\theta_0\) by a statement about the fixed point \(\theta_0\). The function
\begin{equation}\label{eq:profile}
 \Phi(\theta)=\min_{s\ge0}F(\theta,s)
\end{equation}
is convex and has its minimum at \(\widehat\mu\). If \(\widehat\mu>\theta_0\), its slope at \(\theta_0\) is therefore negative. Let \(s\) be the scale that minimizes \(F(\theta_0,\cdot)\). In general it differs from the fitted scale \(\widehat s\), which belongs to the point \(\widehat\mu\). Suppose that \(s>0\), and put \(z_i=(X_i-\theta_0)/s\). We will see that
\begin{equation}\label{eq:outline1}
\begin{gathered}
 \sum_i h(z_i)=Q\qquad\text{and}\qquad\sum_i\psi(z_i)>0,\\
 \text{where}\quad h(z)=1-\frac1{\sqrt{1+2z^2}},\qquad \psi(z)=z(1-h(z))=\frac z{\sqrt{1+2z^2}} .
\end{gathered}
\end{equation}
The first relation holds because the derivative of \(F(\theta_0,\cdot)\) vanishes at \(s\), and the second one expresses the negative slope.

If \(s\) were a fixed number, the \(z_i\) would be independent. For all numbers \(a\) and \(b\ge0\) the relations \eqref{eq:outline1} imply \(\sum_i\{a\,h(z_i)+b\,\psi(z_i)\}\ge aQ\). We choose \(a\), \(b\) and a third number \(B\) such that
\begin{equation}\label{eq:outline2}
 a\,h(z)+b\,\psi(z)\le\log(1+bz+Bz^2)\qquad\text{for all real }z .
\end{equation}
Then \(\prod_i(1+bz_i+Bz_i^2)\ge e^{aQ}\), and by Markov's inequality this has probability at most
\[
 e^{-aQ}\prod_{i=1}^N\E(1+bz_i+Bz_i^2) .
\]
Since the expectations involve only the mean and the variance of \(X_i\), this bound holds for every distribution with variance \(\sigma^2\).

In fact \(s\) depends on the sample. We divide the possible values of \(s\) into finitely many ranges and use different numbers \(a\), \(b\), \(B\) for each of them. Let \(s_1<s_0\) be the ends of one range, and put \(t_i=(X_i-\theta_0)/s_0\). These variables contain a fixed scale and are therefore independent. For \(s=s_0/c\) we have \(z_i=ct_i\), and in place of \eqref{eq:outline2} we require
\[
 a\,h(ct)+\frac bc\,\psi(ct)\le\log(1+bt+Bt^2)\qquad\text{for all real }t\text{ and }1\le c\le s_0/s_1 .
\]
Then the argument applies to all scales in the range at once. The two unbounded ranges, very large scales and scales near zero, are treated separately (Lemma~\ref{lem:ends}). The sum of the bounds over all ranges is a bound for \(\Pp\{\widehat\mu>\theta_0\}\).

\subsection{Consequences of an error}\label{sec:onerror}

We now prove \eqref{eq:outline1}. If \(\sigma=0\), the data are constant and \(\widehat\mu=\mu\), so let \(\sigma>0\) from now on.

\begin{lemma}\label{lem:onerror}
Let \(\theta_0=\mu+\varrho\sigma\) and \(y_i=X_i-\theta_0\), and suppose that \(\widehat\mu>\theta_0\). Let \(s\) minimize \(F(\theta_0,\cdot)\) on \([0,\infty)\). If \(s>0\), then the two relations in \eqref{eq:outline1} hold for \(z_i=y_i/s\). If \(s=0\), then at most \(Q\) of the \(y_i\) are different from zero.
\end{lemma}
\begin{proof}
The function \(\Phi\) in \eqref{eq:profile} is finite and convex, because it is the partial minimum of a jointly convex function. The minimizer of \(F\) is unique, so \(\Phi(\widehat\mu)<\Phi(\theta_0)\). By convexity the right derivative satisfies
\[
 \Phi'_+(\theta_0)\le\frac{\Phi(\widehat\mu)-\Phi(\theta_0)}{\widehat\mu-\theta_0}<0 .
\]

Let \(s>0\). The derivative of \(F(\theta_0,\cdot)\) at \(s\) is
\[
 \sum_i\frac s{\sqrt{s^2+2y_i^2}}-(N-Q)=Q-\sum_ih(y_i/s).
\]
It vanishes, and this is the first relation. For the second relation we compare \(\Phi\) with the function \(F(\cdot,s)\) for this fixed \(s\). We have \(\Phi(\theta)\le F(\theta,s)\) for all \(\theta\), with equality at \(\theta_0\). Comparing difference quotients on the two sides of \(\theta_0\) gives \(\Phi'_+(\theta_0)\le\partial_\theta F(\theta_0,s)\le\Phi'_-(\theta_0)\). Since \(\Phi'_-\le\Phi'_+\) by convexity, all three numbers are equal. Thus
\[
 0>\Phi'_+(\theta_0)=\partial_\theta F(\theta_0,s)
 =-2\sum_i\frac{y_i}{\sqrt{s^2+2y_i^2}}=-2\sum_i\psi(y_i/s),
\]
which is the second relation.

Let \(s=0\). The right derivative of \(F(\theta_0,\cdot)\) at zero is \(\#\{i:y_i=0\}-(N-Q)\), since only the terms with \(y_i=0\) contribute. It is nonnegative at a minimum, so at least \(N-Q\) of the \(y_i\) vanish.
\end{proof}

\subsection{The probability bound for a range of scales}\label{sec:cost}

We now bound the probability of the relations \eqref{eq:outline1} for a range of scales. The residuals \(y_i=X_i-\theta_0\) have the moments
\[
 \E y_i=-\varrho\sigma,\qquad \E y_i^2=V^2,\qquad V=\sigma\sqrt{1+\varrho^2}.
\]
We first choose a convenient unit for the scale. For small \(t\) the function \(h(t)\) is close to \(t^2\). If most residuals are small compared with \(s\), the equation \(\sum_ih(y_i/s)=Q\) therefore says roughly that \(NV^2/s^2=Q\). Since \(Q\) is of the order of \(L\), typical scales are of the order of \(V\sqrt{N/L}\). We measure the scale by the number \(\nu\) in
\begin{equation}\label{eq:units}
 K'=\frac{K}{\sqrt{1+\varrho^2}},\qquad \nu=\frac{V}{s}\sqrt{\frac NL},
\end{equation}
so that a large \(\nu\) means a small scale, and \(\varrho\sigma=K'V\sqrt{2L/N}\). Let \(s_0=(V/\nu_0)\sqrt{N/L}\) be the scale that corresponds to a reference value \(\nu_0>0\), and put \(t_i=y_i/s_0\). These variables are independent, because \(s_0\) is a fixed number, and \(y_i/s=ct_i\) for the scale \(s\) with \(\nu=c\nu_0\).

The following lemma treats the scales with \(\nu_0\le\nu\le\nu_1\). Its condition \eqref{quad} is the inequality at the end of the outline, because by \eqref{eq:outline1}
\[
 a+\frac{bt-a}{\sqrt{1+2c^2t^2}}=a\,h(ct)+\frac bc\,\psi(ct) .
\]

\begin{lemma}\label{lem:interval}
Let \(0<\nu_0\le\nu_1\), let \(a\in\R\), \(b\ge0\) and \(B>b^2/4\), and suppose that
\begin{equation}\label{quad}
 \log(1+bt+Bt^2)\ \ge\ a+\frac{bt-a}{\sqrt{1+2c^2t^2}}
 \qquad\text{for all }t\in\R
\end{equation}
holds for \(c=1\) and for \(c=\nu_1/\nu_0\). The probability that \(\widehat\mu>\theta_0\) and that a positive minimizing scale at \(\theta_0\) has \(\nu\in[\nu_0,\nu_1]\) is at most
\begin{equation}\label{cash}
 e^{-aQ}\left[1+\frac LN\bigl(B\nu_0^2-\sqrt2\,bK'\nu_0\bigr)\right]^N .
\end{equation}
\end{lemma}
\begin{proof}
On the event of the lemma, a product of independent factors that does not depend on the scale is at least \(e^{aQ}\). To show this, we first note that for fixed \(t\) the right side of \eqref{quad} is a monotone function of \(c\), because \(c\) enters only through the denominator. Therefore \eqref{quad} holds for all \(c\in[1,\nu_1/\nu_0]\).

On the event take \(c=\nu/\nu_0\) and sum the right side of \eqref{quad} over \(t=t_i\). By \eqref{eq:outline1} the sum is at least \(aQ\). With \(P(t)=1+bt+Bt^2\), which is positive since \(B>b^2/4\), we get \(\prod_iP(t_i)\ge e^{aQ}\). The numbers \(\nu_0\), \(b\) and \(B\) are fixed, so the factors \(P(t_i)\) are independent. From the first two moments of \(y_i\),
\[
 \E P(t_i)=1-b\nu_0\sqrt{\frac LN}\,\frac{\varrho\sigma}{V}+B\nu_0^2\,\frac LN
 =1+\frac LN\bigl(B\nu_0^2-\sqrt2\,bK'\nu_0\bigr).
\]
Markov's inequality gives \eqref{cash}.
\end{proof}

Very large and very small scales are not covered by finitely many bounded intervals of \(\nu\). For them we compare the sums in \eqref{eq:outline1} at the scale \(s\) with the same sums at the reference scale \(s_0\), and use \eqref{quad} only for \(c=1\).

\begin{lemma}\label{lem:ends}
(i) Let \(a>0\) and let \eqref{quad} hold with \(b=0\) and \(c=1\). The probability that \(\widehat\mu>\theta_0\) and that a positive minimizing scale at \(\theta_0\) has \(\nu\le\nu_0\) is at most \eqref{cash} with \(b=0\).

(ii) Let \(a<0\), \(b>0\), and let \eqref{quad} hold with \(c=1\). The probability that \(\widehat\mu>\theta_0\) and that a minimizing scale at \(\theta_0\) is zero or has \(\nu\ge\nu_0\) is at most \eqref{cash} with \(aQ\) replaced by \((a-b/\sqrt2)Q\).
\end{lemma}
\begin{proof}
(i) Since \(h\) is even and increasing in \(|t|\), and \(\nu\le\nu_0\), we have \(\sum_ih(t_i)\ge\sum_ih(y_i/s)=Q\). Hence \(\sum_ia\,h(t_i)\ge aQ\), and the proof of Lemma~\ref{lem:interval} applies.

(ii) It suffices to prove \(\sum_ih(t_i)\le Q\) and \(\sum_i\psi(t_i)\ge-Q/\sqrt2\) on the event. Since \(a<0<b\), the sum of \(a\,h(t_i)+b\,\psi(t_i)\) over \(i\) is then at least \((a-b/\sqrt2)Q\), and we conclude as before.

If \(s=0\), at most \(Q\) of the \(t_i\) are nonzero by Lemma~\ref{lem:onerror}. Since \(0\le h<1\) and \(|\psi|\le1/\sqrt2\), both inequalities follow.

If \(s>0\), put \(c=\nu/\nu_0\ge1\). The first inequality follows from \(h(t_i)\le h(ct_i)\) and \eqref{eq:outline1}. For the second write \(W_i=1-h(t_i)\) and \(W_i'=1-h(ct_i)\). Then \(0<W_i'\le W_i\le1\), and therefore
\[
 0\le W_i-W_i'\le W_i-W_iW_i'=W_i(1-W_i').
\]
Moreover \(|t_i|W_i=|\psi(t_i)|\le1/\sqrt2\) and \(\sum_it_iW_i'=c^{-1}\sum_i\psi(ct_i)>0\). Hence
\[
 \sum_i\psi(t_i)=\sum_it_iW_i'+\sum_it_i(W_i-W_i')
 \ge-\sum_i|t_i|W_i(1-W_i')\ge-\frac1{\sqrt2}\sum_ih(ct_i)=-\frac Q{\sqrt2}. \qedhere
\]
\end{proof}

\subsection{The sum of the bounds}\label{sec:finite}

For given \(N\), \(\delta\) and \(K\) choose points \(\nu_0<\nu_1<\dots<\nu_J\). Lemma~\ref{lem:ends} covers \(\nu\le\nu_0\) and \(\nu\ge\nu_J\) including scale zero, and Lemma~\ref{lem:interval} covers the intervals between. For each of these \(J+2\) ranges we choose coefficients \((a,b,B)\), and we call a range together with its coefficients a \emph{test}. The sum of the \(J+2\) bounds is an upper bound for \(\Pp(\widehat\mu>\mu+\varrho\sigma)\). The same argument applied to \(-X_1,\dots,-X_N\) bounds the probability of an error to the left by the same number. Thus \(K\) is a valid multiplier if twice the sum is at most \(\delta\).

Table~\ref{tab:tests} shows the four tests for \(N=5{,}000\) and \(\delta=0.05\), where \(Q=1.3481\) and \(K'=1.3103\). Their bounds add up to 0.02500, and most of this comes from the two middle tests. The first of them covers scales \(s=(V/\nu)\sqrt{N/L}\) between about 80 and 185 standard deviations. These scales are large because only about 1.35 units of weight are removed from 5,000 observations.

\begin{table}[htbp]\centering
\caption{The tests behind the entry \(K=1.3117\) for \(N=5{,}000\) and \(\delta=0.05\) (rounded). The last column is the bound for the probability of an error to the right with a scale in the given range.}\label{tab:tests}
\begin{tabular}{lrrrr}\toprule
range of \(\nu\)&\(a\)&\(b\)&\(B\)&bound\\\midrule
\((0,0.220]\) & 6.087 & 0 & 14.363 & 0.00221\\
\([0.220,0.509]\) & 1.526 & 4.422 & 20.290 & 0.01092\\
\([0.509,37.37]\) & \(-0.842\) & 3.577 & 5.583 & 0.00965\\
\([37.37,\infty]\) & \(-2.010\) & 0.085 & 0.0021 & 0.00222\\
\bottomrule\end{tabular}
\end{table}

We found the points \(\nu_j\) and the coefficients by a numerical search. The proof needs only the verification of the tests, which we describe now.

\subsection{Verification of the polynomial inequality and proof of part (i)}\label{sec:quadcheck}

For each test we have to verify \eqref{quad} on the whole line, for one or two values of \(c\). At \(t=0\) both sides are equal, and there we study the sign of the derivative.

Write \(R=\sqrt{1+2c^2t^2}\) and \(P=1+bt+Bt^2\), and let \(D(t)\) be the left side of \eqref{quad} minus its right side. We have \(D(0)=0\) and
\[
 D'(t)=\frac{b+2Bt}{P}-\frac bR+\frac{2c^2t(bt-a)}{R^3}
 =\frac{(b+2Bt)R^3-P(b+2ac^2t)}{PR^3}.
\]
In the last step we used \(bR^2-2c^2t(bt-a)=b+2ac^2t\). Inserting
\[
 R^3-1=(R-1)(R^2+R+1)=2c^2t^2\Bigl(R+\frac1{R+1}\Bigr)
\]
and expanding \((b+2Bt)-P(b+2ac^2t)\), we can take out a factor \(t\) and obtain
\begin{equation}\label{eq:gapder}
 D'(t)=\frac{t\,\mathcal H(t)}{PR^3},\qquad
 \mathcal H(t)=2B-b^2-bBt-2ac^2P+2c^2(b+2Bt)\,t\Bigl(R+\frac1{R+1}\Bigr).
\end{equation}
The line is now divided into three parts. Near zero we show that \(\mathcal H>0\). Then \(D\) decreases to the left of zero and increases to the right, and therefore \(D\ge0\). At a moderate distance from zero we use finitely many intervals. On each of them \(D\) is at least its value at the midpoint minus half the length times an upper bound for \(|D'|\), and the interval is halved if this lower bound is not positive.

For large \(|t|\) we use that the right side of \eqref{quad} is at most \(a_++b/(\sqrt2c)\) with \(a_+=\max(a,0)\), and that \(P(t)\ge1-b|t|+Bt^2\). If \(Bt_0>b\), this lower bound for \(P\) increases for \(|t|\ge t_0\). Hence \eqref{quad} holds for \(|t|\ge t_0\) if in addition
\begin{equation}\label{eq:tail}
 1-bt_0+Bt_0^2>\exp\Bigl(a_++\frac b{\sqrt2\,c}\Bigr).
\end{equation}

\begin{proof}[Proof of Theorem~\ref{thm:sun}(i)]
For all tests behind the 35 entries of Table~\ref{tab:scalar} we verified \eqref{quad} in this way, at both ends of the range of \(c\), and confirmed that twice the sum of the bounds \eqref{cash} is at most \(\delta\). The computation uses ball arithmetic, in which every operation returns an interval that contains the exact result (Section~\ref{sec:computer}). Lemmas~\ref{lem:interval} and \ref{lem:ends} give the theorem.
\end{proof}

\subsection{Proof of part (ii)}\label{sec:contact}

We fix a multiplier larger than one and show that it is valid when \(L\) is large and \(L/N\) is small. For this we use a finite list of tests that does not depend on \(L\) and \(N\). If the bound of each test is exponentially smaller than \(e^{-L}\), then the sum of the bounds is less than \(\delta=e^{-L}\) for large \(L\).

We first look at the bound \eqref{cash} with \(Q=L/3\) and \(K'=1\); the exact values are restored at the end of the proof. Write \(x=\sqrt3\,\nu_0\). Since \(\log(1+z)\le z\), the negative logarithm of \eqref{cash} is at least
\begin{equation}\label{eq:surplus}
 \frac L3\Bigl(a+\sqrt6\,bx-Bx^2\Bigr)=L+\frac L3\,\mathcal S(x),\qquad
 \mathcal S(x)=a+\sqrt6\,bx-Bx^2-3 .
\end{equation}
We call \(\mathcal S\) the \emph{surplus} of the test at \(x\). A test with positive surplus has a bound that is exponentially smaller than \(e^{-L}\).

At the scale \(x=1\) the surplus cannot be made positive. Indeed, by \eqref{eq:gapder} condition \eqref{quad} with \(c=1\) can hold near \(t=0\) only if \(\mathcal H(0)=2B-b^2-2a\ge0\). Inserting \(B\ge a+b^2/2\) into \eqref{eq:surplus} gives
\[
 \mathcal S(x)\le a(1-x^2)-\tfrac12(bx-\sqrt6)^2,
\]
and for \(x=1\) the right side is at most zero. The value zero is attained for \(a=0\), \(b=\sqrt6\), \(B=3\). For these coefficients
\[
 \log(1+\sqrt6\,t+3t^2)-\frac{\sqrt6\,t}{\sqrt{1+2t^2}}=\frac92t^4+O(t^5).
\]
The two sides of \eqref{quad} thus agree up to the third order at \(t=0\), and a small change of one coefficient alone can violate \eqref{quad}. For \(x\) near one we therefore change all three coefficients together, as functions of \(x\). Lemma~\ref{lem:contact} does this. Lemma~\ref{lem:other} treats the scales away from \(x=1\), where a positive surplus is possible.

\begin{lemma}\label{lem:contact}
Let \(x=1+e\) with \(|e|\le10^{-4}\), and put
\[
 a=-\frac{7e}3,\qquad b=\sqrt6\Bigl(1-\frac e3\Bigr),\qquad
 B=3-\frac{13e}3+C_*e^2,\qquad C_*=\frac{53}{15}.
\]
Then \eqref{quad} holds with \(c=1\), and \(\mathcal S(x)\ge0\).
\end{lemma}
\begin{proof}
When we expand the surplus in powers of \(e\), the terms of order zero and one cancel, and
\[
 \mathcal S(1+e)=e^2\Bigl[\frac2{15}+\Bigl(\frac{13}3-2C_*\Bigr)e-C_*e^2\Bigr]\ge0 .
\]

For \eqref{quad} we use \eqref{eq:gapder} with \(c=1\). The coefficient \(B\) was chosen so that \(2B-b^2-2a=\frac{32}5e^2\). The terms of first order in \(t\) are
\[
 -bB-2ab+3b=b(3-B-2a)=b(9-C_*e)e ,
\]
where the \(3b\) comes from the value \(R+1/(R+1)=3/2\) at \(t=0\). For the rest we use
\[
 R+\frac1{R+1}-\frac32=(R-1)\Bigl(1-\frac1{2(R+1)}\Bigr),\qquad R-1=\frac{2t^2}{R+1}.
\]
Altogether
\begin{equation}\label{eq:contactH}
 \mathcal H(t)=\frac{32}5e^2+b(9-C_*e)\,e\,t+\mathcal J(t)\,t^2,\quad
 \mathcal J(t)=6B-2aB+\frac{4(b+2Bt)t}{R+1}\Bigl(1-\frac1{2(R+1)}\Bigr).
\end{equation}

First let \(|t|\le10^{-3}\), and write \(\omega=1/(PR^3)\). Integrating \(D'(t)=t\,\omega\mathcal H\) from zero to \(t\) with the substitution \(t'=zt\), we get
\[
 \frac{D(t)}{t^2}=\int_0^1\omega(zt)\Bigl\{\frac{32}5e^2z+b(9-C_*e)\,et\,z^2+\mathcal J(zt)\,t^2z^3\Bigr\}dz .
\]
This is \(\alpha_1e^2+\alpha_2et+\alpha_3t^2\), where
\[
 \alpha_1\text{ is in the range of }\tfrac{16}5\,\omega,\qquad
 \alpha_2\text{ in that of }\tfrac13b(9-C_*e)\,\omega,\qquad
 \alpha_3\text{ in that of }\tfrac14\,\omega\mathcal J,
\]
each taken over \(|t'|\le10^{-3}\). A quadratic form is positive if its diagonal coefficients are positive and \(\alpha_2^2<4\alpha_1\alpha_3\). At \(e=t=0\) we have \(\alpha_2^2=54\) and \(4\alpha_1\alpha_3=57.6\). A computation with ball arithmetic encloses the three ranges and confirms the strict inequality for all \(|e|\le10^{-4}\).

For \(10^{-3}\le|t|\le8\) the computation confirms \(\mathcal H>0\) by subdivision, so \(D\) increases with \(|t|\) and stays positive. For \(|t|\ge8\) it confirms \eqref{eq:tail} with \(t_0=8\) and \(Bt_0>b\).
\end{proof}

\begin{lemma}\label{lem:other}
The set \([1/4,64]\setminus(1-10^{-4},1+10^{-4})\) is covered by finitely many closed intervals such that on each of them one triple \((a,b,B)\) with \(b>0\) satisfies \eqref{quad} with \(c=1\) and has positive surplus for every \(x\) in the interval. At \(x=1/4\) there is a triple with \(a>0\), \(b=0\), and at \(x=64\) a triple with \(a<0\), \(b>0\), both satisfying \eqref{quad} with \(c=1\) and
\[
 \mathcal S(x)-\frac b{\sqrt2}>0 .
\]
\end{lemma}
\begin{proof}
Condition \eqref{quad} with \(c=1\) does not involve \(x\). We used 71 intervals \([x_-,x_+]\) between \(1/4\) and \(0.99991\) and between \(1.00009\) and 64. For each of them the computation verifies \eqref{quad} for one triple with \(B<(a+\sqrt6\,bx-3)/x^2\) at \(x=x_-\) and \(x=x_+\). The last condition says that \(\mathcal S\) is positive at both ends. Since \(\mathcal S\) is a concave function of \(x\), it is positive on the whole interval. The two tests at the ends are verified in the same way.
\end{proof}

\begin{proof}[Proof of Theorem~\ref{thm:sun}(ii)]
We enlarge \(K'\) slightly, which makes every surplus positive, and then use compactness to pass from one test for each \(x\) to finitely many tests.

\emph{A positive surplus for every \(x\).} Fix \(\epsilon>0\) and let \(K'=1+\epsilon\). In \eqref{cash} the number \(K'\) multiplies \(b\), so the term \(\sqrt6\,bx\) in the surplus is now multiplied by \(1+\epsilon\). For every \(x\in[1/4,64]\) the test in Lemma~\ref{lem:contact} or \ref{lem:other} has \(b>0\) and nonnegative surplus, so its new surplus is positive.

\emph{Each test works in a neighbourhood.} Consider the test at a point \(x\). We increase \(B\) by a small \(\kappa>0\) such that the surplus stays positive. We claim that \eqref{quad} then holds not only for \(c=1\) but for all \(c\) in a neighbourhood of one. Let \(\phi_c(t)\) be the right side of \eqref{quad}. Its derivative in \(c\) is
\[
 -\frac{2ct^2(bt-a)}{(1+2c^2t^2)^{3/2}} .
\]
Divided by \(t^2\), this is bounded uniformly in \(t\in\R\) and \(c\in[\frac12,2]\). The function \(e^{\phi_c(t)}\) is bounded uniformly as well, since \(\phi_c\le a_++b/(\sqrt2c)\). Hence there is a constant \(C\) with \(e^{\phi_c(t)}\le e^{\phi_1(t)}+{C|c-1|t^2}\). With the old \(B\) we had \(e^{\phi_1(t)}\le1+bt+Bt^2\). It follows that \(e^{\phi_c(t)}\le1+bt+(B+\kappa)t^2\) when \(C|c-1|\le\kappa\), as claimed.

By Lemma~\ref{lem:interval} the modified test at \(x\) covers all scales with \(\sqrt3\,\nu\in[x,x(1+\kappa/C)]\). It also covers scales slightly to the left of \(x\) if we lower its reference point a little, because the surplus is continuous. The open neighbourhoods obtained in this way cover the compact interval \([1/4,64]\), so finitely many of them suffice. We add the two end tests of Lemma~\ref{lem:other}, which are handled by Lemma~\ref{lem:ends}.

\emph{The sum of the bounds.} Let \(J_\epsilon\) be the number of tests and \(3\gamma_\epsilon>0\) the smallest surplus, where \(b/\sqrt2\) is subtracted for the end test at 64. Neither number depends on \(L\), on \(N\) or on the distribution. For \(L\ge3\) we have \(Q=L/3+0.35\), which changes the exponent \(aQ\) by at most a constant \(C_\epsilon\). Each test therefore has a bound of at most \(\exp(-L-\gamma_\epsilon L+C_\epsilon)\), and
\[
 \Pp(|\widehat\mu-\mu|>\varrho\sigma)\le2J_\epsilon\,e^{C_\epsilon-\gamma_\epsilon L}\,e^{-L}\le e^{-L}
\]
for all sufficiently large \(L\). By \eqref{eq:rho} and \eqref{eq:units}, \(K'=1+\epsilon\) corresponds to
\[
 K=\frac{1+\epsilon}{\sqrt{1-2(1+\epsilon)^2L/N}},
\]
which tends to \(1+\epsilon\) as \(L/N\to0\). Since \(\epsilon\) is arbitrary, the multiplier can be taken as \(1+o(1)\), uniformly over all distributions with finite variance.
\end{proof}

\section{Proof for several means}\label{sec:vector}

Now \(d\ge2\), and the observations satisfy the conditions of Theorem~\ref{thm:vector}. We continue to write \(\varrho=K\sqrt{2L/N}\).

\subsection{Outline}\label{sec:vecidea}

Suppose that \(\|\widehat\mu-\mu\|>\varrho\sigma\), and let \(v\) be the direction of \(\widehat\mu-\mu\). Let \(s\) minimize \(F(\theta_0,\cdot)\) at \(\theta_0=\mu+\varrho\sigma v\). As for one mean, \(s\) satisfies an equation, and the slope of \(F\) at \(\theta_0\) in the direction \(v\) is negative. The new difficulty is that \(v\) and \(\theta_0\) depend on the data, so that the terms of the two relations are not independent.

We therefore compare with \(\mu\) instead of \(\theta_0\). A deterministic inequality (Lemma~\ref{lem:transfer}) transfers the two relations to the vectors \((X_i-\mu)/s\), and it shows that an error makes the vector \(T=\sum_i\psi((X_i-\mu)/s)\) long, where \(\psi\) is the function in \eqref{eq:outline1}, extended to vectors in \eqref{eq:hvec} below. The vectors \(X_i-\mu\) are independent and do not involve \(v\), but the direction of \(T\) is unknown. For this reason we average \(e^{u^\top T}\) over all unit vectors \(u\), as in \cite{cg17,cg,sphere}. For a random vector \(U\) that is uniform on the unit sphere of \(\R^d\) and has first coordinate \(U_1\), let
\begin{equation}\label{eq:Fd}
 F_d(z)=\E e^{zU_1}
     =\sum_{j\ge0}\frac{z^{2j}}{2^jj!\,d(d+2)\cdots(d+2j-2)} .
\end{equation}
By symmetry the average is \(F_d(\|T\|)\), which depends only on the length of \(T\). The series is obtained by writing a standard Gaussian vector as its length times an independent uniform direction and dividing the even moments of a coordinate by those of the length. The function \(F_d\) is even and increases on \([0,\infty)\).

As in Section~\ref{sec:cost} the possible scales are divided into ranges, each with its own polynomial, as in \eqref{eq:outline2}. The expectations of the test functions are bounded for all covariance matrices below \(\sigma^2I\) at once (Lemma~\ref{lem:moment}), so the matrix need not be known.

\subsection{The two relations in several dimensions}\label{sec:vecerror}

We extend the functions in \eqref{eq:outline1} to vectors \(y\in\R^d\) by
\begin{equation}\label{eq:hvec}
 h(y)=1-\frac1{\sqrt{1+2\|y\|^2}},\qquad \psi(y)=(1-h(y))\,y=\frac y{\sqrt{1+2\|y\|^2}} .
\end{equation}

By Lemma~\ref{lem:unique} the estimate is a measurable function of the data. If \(\sigma=0\), all observations equal \(\mu\) and the error is zero. From now on let \(\sigma>0\).

\begin{lemma}\label{lem:vecerror}
Suppose that \(\|\widehat\mu-\mu\|>\varrho\sigma\). Let \(v=(\widehat\mu-\mu)/\|\widehat\mu-\mu\|\) and \(\theta_0=\mu+\varrho\sigma v\), and let \(s\) minimize \(F(\theta_0,\cdot)\) on \([0,\infty)\). If \(s>0\), then \(y_i=(X_i-\theta_0)/s\) satisfy
\begin{equation}\label{eq:vecrel}
 \sum_ih(y_i)=Q\qquad\text{and}\qquad v^\top\sum_i\psi(y_i)>0 .
\end{equation}
If \(s=0\), then at most \(Q\) of the observations differ from \(\theta_0\).
\end{lemma}
\begin{proof}
On the line through \(\mu\) and \(\widehat\mu\) the argument of Lemma~\ref{lem:onerror} applies. Let \(\Phi(\theta)=\min_{s\ge0}F(\theta,s)\) and consider the convex function \(z\mapsto\Phi(\mu+zv)\) of a real variable. Its unique minimizer is \(z=\|\widehat\mu-\mu\|>\varrho\sigma\), and therefore its right derivative at \(z=\varrho\sigma\) is negative. The proof of Lemma~\ref{lem:onerror} now applies to this function. The derivative of \(F(\mu+zv,s)\) in \(z\) at \(z=\varrho\sigma\) is \(-2v^\top\sum_i\psi(y_i)\) for \(s>0\), and the statement for \(s=0\) follows from the right derivative of \(F(\theta_0,\cdot)\) at zero.
\end{proof}

\subsection{Transfer from \texorpdfstring{\(\theta_0\)}{theta0} to the mean}\label{sec:transfer}

The relations \eqref{eq:vecrel} concern the observations relative to \(\theta_0\). In units of \(s\) the observations relative to \(\mu\) are \(y_i+kv\) with \(k=\varrho\sigma/s\). The next lemma is deterministic and compares the sums of \(h\) and \(\psi\) over these two sets of vectors. When \(k\) and \(Q/N\) are small, it says that the sum of \(h\) stays close to \(Q\), and that the sum of \(\psi\) in the direction \(v\) increases by about \(kN\). This increase is what makes a large error improbable, since the vectors \(X_i-\mu\) have mean zero. We use the constant
\[
 e_0=\frac{3\sqrt6}8=0.91855\ldots
\]

\begin{lemma}\label{lem:transfer}
Let \(y_1,\dots,y_N\in\R^d\), let \(v\) be a unit vector and \(0\le k\le1\). Suppose that \(\sum_ih(y_i)\le Q\), and put \(g=v^\top\sum_i\psi(y_i)\) and \(t_i=y_i+kv\). Then
\begin{align}
 v^\top\sum_i\psi(t_i)&\ge(1-3k^2)\,g+k\bigl[N-3Q-3e_0kQ-k^2N\bigr],\label{eq:tr1}\\
 \sum_ih(t_i)&\le Q(1+2e_0k)+k^2N+2kg .\label{eq:tr2}
\end{align}
If moreover \(\sum_ih(y_i)=Q\) and \(g\ge0\), then
\begin{equation}\label{eq:tr3}
 \sum_ih(t_i)\ge Q(1-2e_0k)-\tfrac58k^2\bigl[Q(1+2e_0k)+k^2N\bigr].
\end{equation}
\end{lemma}
\begin{proof}
We move each \(y_i\) to \(t_i\) along a segment and bound the derivatives of the two sums.

For \(y\in\R^d\) write \(W=1-h(y)=(1+2\|y\|^2)^{-1/2}\in(0,1]\), so that \(2\|y\|^2W^2=1-W^2\). Differentiation gives
\begin{equation}\label{eq:hessian}
 \nabla h=2W^3y,\qquad \nabla^2h=2W^3I-12W^5yy^\top,\qquad D\psi=WI-2W^3yy^\top .
\end{equation}
The symmetric matrix \(D\psi\) has the eigenvalue \(W\) orthogonal to \(y\) and \(W-2W^3\|y\|^2=W^3\) in the direction of \(y\). Since \(W^3-3W+2=(1-W)^2(W+2)\ge0\), both are at least \(3W-2\). Hence
\begin{equation}\label{eq:Dpsi}
 v^\top D\psi(y)\,v\ge1-3h(y).
\end{equation}

We now follow the sum of \(h\) along the segments from \(y_i\) to \(t_i\). Let \(q(z)=\sum_ih(y_i+zkv)\) for \(0\le z\le1\), and let \(q_0=q(0)\le Q\). With \(W_i=1-h(y_i)\),
\[
 q'(0)=2k\sum_iW_i^3\,v^\top y_i=2k(g-e),\qquad e=\sum_iW_i(1-W_i^2)\,v^\top y_i .
\]
Since \(\|y_i\|W_i=\sqrt{(1-W_i^2)/2}\), we have
\[
 |e|\le\frac1{\sqrt2}\sum_i(1-W_i^2)^{3/2}
 =\frac1{\sqrt2}\sum_i(1+W_i)^{3/2}(1-W_i)^{1/2}\,h(y_i)\le e_0q_0\le e_0Q .
\]
Here we used that \((1+W)^{3/2}(1-W)^{1/2}\) is largest at \(W=\frac12\), where it equals \(3\sqrt3/4=\sqrt2\,e_0\). By \eqref{eq:hessian} \(\nabla^2h\preceq2I\), so \(q''\le2k^2N\) and
\begin{equation}\label{eq:qz}
 q(z)\le Q+2zk(g+e_0Q)+z^2k^2N .
\end{equation}
At \(z=1\) this is \eqref{eq:tr2}. For \eqref{eq:tr1} we integrate \eqref{eq:Dpsi} along the same segments and use \eqref{eq:qz},
\begin{align*}
 v^\top\sum_i\psi(t_i)-g&\ge k\int_0^1\bigl(N-3q(z)\bigr)\,dz\\
 &\ge k\Bigl[N-3Q-3k(g+e_0Q)-k^2N\Bigr],
\end{align*}
which is \eqref{eq:tr1}.

For \eqref{eq:tr3} we need a lower bound for \(q''\). The eigenvalue of \(\nabla^2h\) in the direction of \(y\) is \(2W^3-12W^5\|y\|^2=6W^5-4W^3\), and the others are positive. On \([0,1]\) we have
\begin{equation}\label{eq:poly}
 4W^3-6W^5\le\tfrac54(1-W).
\end{equation}
This polynomial inequality was verified by exact root counting (Section~\ref{sec:computer}). It follows that \(\nabla^2h\succeq-\frac54h\,I\) and \(q''(z)\ge-\frac54k^2q(z)\). By \eqref{eq:qz} and \(g\ge0\) the values \(q(z)\) are at most \(Q(1+2e_0k)+k^2N+2kg\). If \(q_0=Q\), Taylor's formula gives
\begin{align*}
 q(1)&\ge Q+2k(g-e_0Q)-\tfrac58k^2\bigl[Q(1+2e_0k)+k^2N+2kg\bigr]\\
 &=Q(1-2e_0k)-\tfrac58k^2\bigl[Q(1+2e_0k)+k^2N\bigr]+2kg\bigl(1-\tfrac58k^2\bigr).
\end{align*}
The last term is nonnegative, and \eqref{eq:tr3} follows.
\end{proof}

\subsection{Probability bounds for ranges of the scale}\label{sec:vectests}

We measure the scale by
\begin{equation}\label{eq:eta}
 \eta=\frac{N\sigma^2}{s^2}.
\end{equation}
In the notation of \eqref{eq:units} this is \(L\nu^2\), with \(\sigma\) in place of \(V\). A large \(\eta\) means a small scale, and \(\eta=\infty\) stands for \(s=0\). With \(\varrho=K\sqrt{2L/N}\) the number \(k\) of Lemma~\ref{lem:transfer} becomes
\begin{equation}\label{eq:kappa}
 k(\eta)=\frac{\varrho\sigma}s=\frac{K\sqrt{2L\eta}}N .
\end{equation}

For a reference value \(\eta_0>0\) let \(s_0=\sigma\sqrt{N/\eta_0}\) and \(\xi_i=(X_i-\mu)/s_0\). The vectors \(\xi_i\) are independent, have mean zero, and satisfy \(\Cov(\xi_i)\preceq(\eta_0/N)I\). For a unit vector \(u\) and constants \(b\ge0\), \(C\ge0\) and \(B\) with \(B+C>0\) we use the test function
\begin{equation}\label{eq:Pu}
 P_u(\xi)=1+b\,u^\top\xi+B(u^\top\xi)^2+C\|\xi\|^2,\qquad \xi\in\R^d .
\end{equation}
It takes the place of the polynomial \(1+bt+Bt^2\) for one mean. The term with \(C\) is needed because the weight of an observation depends on its whole length and not only on its projection. The coefficient \(B\) may be negative.

\begin{lemma}\label{lem:moment}
Suppose that \(P_u\ge0\) for every unit vector \(u\), and let \(U\) be uniform on the unit sphere and independent of the data. Then
\begin{equation}\label{eq:moment}
 \E\prod_{i=1}^NP_U(\xi_i)\le\Bigl(1+\frac{\eta_0}N(B+dC)\Bigr)^N .
\end{equation}
\end{lemma}
\begin{proof}
Fix \(u\) and let \(\Lambda\) be the covariance matrix of one \(\xi_i\), with eigenvalues \(\lambda_1,\dots,\lambda_d\) and orthonormal eigenvectors \(w_1,\dots,w_d\). Since \(\E\xi_i=0\),
\[
 \E P_u(\xi_i)=1+B\,u^\top\Lambda u+C\tr\Lambda=1+\sum_{m=1}^d\lambda_m\bigl(B(u^\top w_m)^2+C\bigr).
\]
Because \(0\le(u^\top w_m)^2\le1\), each bracket is at least \(\min(C,B+C)\ge0\). Therefore the sum does not decrease when every \(\lambda_m\) is replaced by its upper bound \(\eta_0/N\), and it then equals \((\eta_0/N)(B+dC)\). The observations are independent, so \(\E\prod_iP_u(\xi_i)\) is at most the right side of \eqref{eq:moment}. This holds for every \(u\), and we average over \(u=U\).
\end{proof}

The next condition corresponds to \eqref{quad}. For \(c\ge1\) we require
\begin{equation}\label{eq:rowd}
 1+bx+Bx^2+Cr^2\ \ge\ \exp\Bigl\{a+\frac{bx-a}{\sqrt{1+2c^2r^2}}\Bigr\}\qquad\text{whenever }|x|\le r .
\end{equation}
Here \(r\) stands for \(\|\xi\|\) and \(x\) for \(u^\top\xi\). By \eqref{eq:hvec} the exponent then equals \(a\,h(c\xi)+(b/c)\,u^\top\psi(c\xi)\). Since the right side is positive, \eqref{eq:rowd} also implies \(P_u>0\), as Lemma~\ref{lem:moment} requires.

We can now bound the probability of an error with a scale in a bounded range. For a scale with \(\eta_0\le\eta\le\eta_1\) let \(c=\sqrt{\eta/\eta_0}\). Lemma~\ref{lem:transfer} bounds the sum of the \(h(c\xi_i)\) from above and the length of the sum of the \(\psi(c\xi_i)\) from below. To write these bounds down, put
\begin{equation}\label{eq:AR}
\begin{gathered}
 c_1=\sqrt{\eta_1/\eta_0},\qquad k=k(\eta_1),\qquad
 A=K\sqrt{2L\eta_0}\Bigl[1-\frac{3Q+3e_0kQ}N-k^2\Bigr],\\
 R=Q(1+2e_0k)+k^2N .
\end{gathered}
\end{equation}
Up to terms with \(g\), \(R\) is the first bound and \(A\) is the second one divided by \(c\). To leading order \(R\) is \(Q\) and \(A\) is \(K\sqrt{2L\eta_0}\). We write \(f_d=(\log F_d)'\). The function \(\log F_d\) is convex, because it is the logarithm of a moment generating function, and \(f_d\ge0\) on \([0,\infty)\).

The number \(g\) in Lemma~\ref{lem:transfer} is unknown. If \(a<0\), a large \(g\) can increase the sum of the \(h(c\xi_i)\), which weakens the bound, but it also makes the sum of the \(\psi(c\xi_i)\) longer. Condition \eqref{eq:side} in the next lemma says that the second effect prevails.

\begin{lemma}\label{lem:mid}
Let \(b>0\), and let \eqref{eq:rowd} hold for \(c=1\) and \(c=c_1\). Suppose that \(3k^2<1\) and \(A>0\). If \(a\ge0\), put \(\ell=Q(1-2e_0k)-\frac58k^2R\). If \(a<0\), put \(\ell=R\) and suppose in addition that
\begin{equation}\label{eq:side}
 \frac b{c_1}(1-3k^2)\,f_d(bA)\ge2|a|k .
\end{equation}
The probability that \(\|\widehat\mu-\mu\|>\varrho\sigma\) and that a positive minimizing scale at \(\theta_0\) has \(\eta\in[\eta_0,\eta_1]\) is at most
\begin{equation}\label{eq:midbound}
 \frac{e^{-a\ell}}{F_d(bA)}\Bigl(1+\frac{\eta_0}N(B+dC)\Bigr)^N .
\end{equation}
\end{lemma}
\begin{proof}
We bound the average of the product \(\prod_iP_U(\xi_i)\) from below on the event, by the deterministic Lemma~\ref{lem:transfer}, and its expectation from above, by Lemma~\ref{lem:moment}. We show that the lower bound for the product is smallest for \(g=0\).

On this event let \(c=\sqrt{\eta/\eta_0}=s_0/s\in[1,c_1]\) and \(k'=k(\eta)\le k\). Then \(c\,\xi_i=(X_i-\mu)/s=y_i+k'v\) are the vectors \(t_i\) of Lemma~\ref{lem:transfer} with \(k'\) in place of \(k\), and \eqref{eq:vecrel} provides its hypotheses with \(g>0\). For fixed \(\xi\) and \(u\) the exponent in \eqref{eq:rowd} is a monotone function of \(c\), so \eqref{eq:rowd} holds for all \(c\in[1,c_1]\). We multiply these inequalities over \(i\) and average over \(U\),
\[
 \E_U\prod_iP_U(\xi_i)\ge\exp\Bigl\{a\sum_ih(t_i)\Bigr\}\,F_d\Bigl(\frac bc\|T\|\Bigr),\qquad T=\sum_i\psi(t_i).
\]

We bound both factors from below. By \eqref{eq:tr1} and \(k'N/c=K\sqrt{2L\eta_0}\),
\[
 \frac{\|T\|}c\ge\frac{v^\top T}c\ge\frac{1-3k'^2}c\,g+K\sqrt{2L\eta_0}\Bigl[1-\frac{3Q+3e_0k'Q}N-k'^2\Bigr]
 \ge A+\frac{1-3k^2}{c_1}\,g .
\]
If \(a\ge0\), then \(\sum_ih(t_i)\ge\ell\) by \eqref{eq:tr3}, whose right side decreases in \(k\). Since \(F_d\) increases, the product is at least \(e^{a\ell}F_d(bA)\).

If \(a<0\), then \(a\sum_ih(t_i)\ge aR-2|a|kg\) by \eqref{eq:tr2}. By the convexity of \(\log F_d\) and by \eqref{eq:side},
\[
 \log F_d\Bigl(bA+\frac b{c_1}(1-3k^2)g\Bigr)\ge\log F_d(bA)+\frac b{c_1}(1-3k^2)f_d(bA)\,g\ge\log F_d(bA)+2|a|kg .
\]
The terms with \(g\) cancel, and the product is again at least \(e^{a\ell}F_d(bA)\). Now \eqref{eq:moment} and Markov's inequality give \eqref{eq:midbound}.
\end{proof}

It remains to treat very large and very small scales. As in Lemma~\ref{lem:ends} we compare the sums at the scale \(s\) with the sums at the reference scale \(s_0\).

\begin{lemma}\label{lem:vecends}
(i) Let \(a>0\) and let \eqref{eq:rowd} hold with \(b=B=0\) and \(c=1\). Suppose that \(\varrho\sqrt{\eta_0}<\sqrt Q\). The probability that \(\|\widehat\mu-\mu\|>\varrho\sigma\) and that a positive minimizing scale at \(\theta_0\) has \(\eta\le\eta_0\) is at most
\begin{equation}\label{eq:largebound}
 \exp\bigl\{-a(\sqrt Q-\varrho\sqrt{\eta_0})^2\bigr\}\Bigl(1+\frac{\eta_0dC}N\Bigr)^N .
\end{equation}

(ii) Let \(a\le0\) and \(b>0\), and let \eqref{eq:rowd} hold with \(c=1\). Define \(k\), \(A\) and \(R\) by \eqref{eq:AR} with \(\eta_1=\eta_0\), and suppose that \(3k^2<1\),
\begin{equation}\label{eq:side2}
 z_0=b\Bigl[A-(1-3k^2)\frac Q{\sqrt2}\Bigr]>0\qquad\text{and}\qquad b(1-3k^2)f_d(z_0)\ge2|a|k .
\end{equation}
The probability that \(\|\widehat\mu-\mu\|>\varrho\sigma\) and that a minimizing scale at \(\theta_0\) is zero or has \(\eta\ge\eta_0\) is at most
\begin{equation}\label{eq:smallbound}
 \frac{\exp\{|a|(R-\sqrt2\,kQ)\}}{F_d(z_0)}\Bigl(1+\frac{\eta_0}N(B+dC)\Bigr)^N .
\end{equation}
\end{lemma}
\begin{proof}
(i) Large scales make the residuals small, so here the sum of the \(h(\xi_i)\) alone is large enough. We need a lower bound for it. Put \(k_0=k(\eta_0)\) and \(\zeta_i=(X_i-\theta_0)/s_0=\xi_i-k_0v\). Since \(s\ge s_0\) and \(h(y)\) increases with \(\|y\|\), we have \(\sum_ih(\zeta_i)\ge\sum_ih(y_i)=Q\).

To compare \(h(\zeta_i)\) with \(h(\xi_i)\), write \(h(y)=\phi(\|y\|^2)\) with \(\phi(p)=1-(1+2p)^{-1/2}\). This function is concave with \(\phi(0)=0\) and \(\phi'\le1\), and therefore \(\phi((1+\epsilon)p+p')\le(1+\epsilon)\phi(p)+p'\) for \(\epsilon,p,p'\ge0\). For \(\epsilon>0\) we have \(\|\zeta_i\|^2\le(1+\epsilon)\|\xi_i\|^2+(1+1/\epsilon)k_0^2\), which gives
\[
 h(\zeta_i)\le(1+\epsilon)h(\xi_i)+(1+1/\epsilon)k_0^2 .
\]
We sum over \(i\) and minimize over \(\epsilon\). With \(H=\sum_ih(\xi_i)\) and \(k_0\sqrt N=\varrho\sqrt{\eta_0}\), by \eqref{eq:kappa}, the result is
\[
 Q\le\bigl(\sqrt H+\varrho\sqrt{\eta_0}\bigr)^2,\qquad\text{that is,}\qquad H\ge\bigl(\sqrt Q-\varrho\sqrt{\eta_0}\bigr)^2 .
\]
By \eqref{eq:rowd} \(\prod_i(1+C\|\xi_i\|^2)\ge e^{aH}\), and \eqref{eq:moment} and Markov's inequality give \eqref{eq:largebound}.

(ii) Here we know the two sums only at a scale below \(s_0\). At \(s_0\) the number \(g\) can be negative, and we need a lower bound for it. Let \(\zeta_i=(X_i-\theta_0)/s_0\) and \(g=v^\top\sum_i\psi(\zeta_i)\). We first show that
\begin{equation}\label{eq:gsmall}
 \sum_ih(\zeta_i)\le Q\qquad\text{and}\qquad g\ge-Q/\sqrt2 .
\end{equation}
If \(s=0\), at most \(Q\) of the \(\zeta_i\) are nonzero by Lemma~\ref{lem:vecerror}, and \eqref{eq:gsmall} follows from \(h<1\) and \(\|\psi\|\le1/\sqrt2\). If \(s>0\), we have \(s\le s_0\). The proof of Lemma~\ref{lem:ends}(ii) applies to \(\zeta_i\) in place of \(t_i\), with \(v^\top \zeta_i\) in the sums and with \(|v^\top \zeta_i|(1-h(\zeta_i))\le\|\psi(\zeta_i)\|\le1/\sqrt2\).

By \eqref{eq:gsmall} we may use \eqref{eq:tr1} and \eqref{eq:tr2} for \(\xi_i=\zeta_i+kv\). As in the proof of Lemma~\ref{lem:mid}, now with \(c=1\), the average of \(\prod_iP_U(\xi_i)\) is at least \(e^{G(g)}\), where
\[
 G(g)=a(R+2kg)+\log F_d\bigl(b[A+(1-3k^2)g]\bigr).
\]
The argument of \(F_d\) is positive for \(g\ge-Q/\sqrt2\) by \eqref{eq:side2}. The function \(G\) is convex, and its derivative at \(g=-Q/\sqrt2\) is \(-2|a|k+b(1-3k^2)f_d(z_0)\ge0\). Hence \(G(g)\ge G(-Q/\sqrt2)=-|a|(R-\sqrt2\,kQ)+\log F_d(z_0)\), and \eqref{eq:smallbound} follows as before.
\end{proof}

\subsection{The sum of the bounds and proof of part (i)}\label{sec:vecproof}

For given \(d,N,\delta,Q,K\) choose numbers \(\eta_0<\eta_1<\dots<\eta_J\). Lemma~\ref{lem:vecends} covers \(\eta\le\eta_0\) and \(\eta\ge\eta_J\) including scale zero, and Lemma~\ref{lem:mid} covers the intervals between. The sum of the \(J+2\) bounds is an upper bound for the probability of an error larger than \(\varrho\sigma\). All directions are covered by the average over \(U\), so no factor two is needed here.

For example, nine tests are enough for \(d=5\), \(N=5{,}000\) and \(\delta=0.001\). Most of the sum comes from two ranges of the scale, from 48 to 83 standard deviations, and from the last range, which contains the very small scales. Scales of the first kind are typical when \(\Sigma\) is close to \(\sigma^2I\).

\begin{table}[htbp]\centering\small
\caption{Multipliers \(K\) of the estimator \eqref{eq:joint} for \(d\) means, for five levels \(\delta\). The rows \(N=\infty\) are explained in Theorem~\ref{thm:vector}(ii). Since \(c_N\) in \eqref{eq:Qd} changes with \(N\), the entries need not decrease in \(N\).}\label{tab:vec}
\setlength{\tabcolsep}{3.2pt}
\begin{tabular}{rrrrrrr@{\hspace{14pt}}rrrrrrr}\toprule
\(d\)&\(N\)&0.05&0.01&0.001&0.0001&\(10^{-6}\)&\(d\)&\(N\)&0.05&0.01&0.001&0.0001&\(10^{-6}\)\\\midrule
2 & 500 & 1.656 & 1.523 & 1.405 & 1.360 & 1.331 & 10 & 500 & 2.739 & 2.421 & 2.190 & 2.060 & 1.920\\
 & 2{,}000 & 1.606 & 1.456 & 1.356 & 1.317 & 1.247 &  & 2{,}000 & 2.636 & 2.306 & 2.063 & 1.925 & 1.778\\
 & 5{,}000 & 1.598 & 1.445 & 1.339 & 1.282 & 1.250 &  & 5{,}000 & 2.624 & 2.292 & 2.043 & 1.898 & 1.737\\
 & 20{,}000 & 1.585 & 1.431 & 1.325 & 1.269 & 1.231 &  & 20{,}000 & 2.610 & 2.276 & 2.025 & 1.882 & 1.725\\
 & 50{,}000 & 1.582 & 1.429 & 1.322 & 1.266 & 1.228 &  & 50{,}000 & 2.608 & 2.273 & 2.022 & 1.878 & 1.722\\
 & \(\infty\) & 1.580 & 1.427 & 1.320 & 1.265 & 1.225 &  & \(\infty\) & 2.606 & 2.271 & 2.020 & 1.877 & 1.721\\
\addlinespace[4pt]
3 & 500 & 1.842 & 1.666 & 1.548 & 1.514 & 1.424 & 20 & 500 & 3.664 & 3.186 & 2.849 & 2.665 & 2.465\\
 & 2{,}000 & 1.787 & 1.606 & 1.477 & 1.408 & 1.355 &  & 2{,}000 & 3.505 & 3.017 & 2.661 & 2.457 & 2.239\\
 & 5{,}000 & 1.779 & 1.595 & 1.461 & 1.387 & 1.315 &  & 5{,}000 & 3.459 & 2.975 & 2.615 & 2.404 & 2.166\\
 & 20{,}000 & 1.766 & 1.582 & 1.446 & 1.374 & 1.307 &  & 20{,}000 & 3.444 & 2.957 & 2.596 & 2.384 & 2.148\\
 & 50{,}000 & 1.764 & 1.579 & 1.444 & 1.372 & 1.306 &  & 50{,}000 & 3.441 & 2.954 & 2.592 & 2.380 & 2.144\\
 & \(\infty\) & 1.762 & 1.577 & 1.442 & 1.370 & 1.305 &  & \(\infty\) & 3.439 & 2.951 & 2.590 & 2.378 & 2.142\\
\addlinespace[4pt]
5 & 500 & 2.151 & 1.925 & 1.764 & 1.675 & 1.593 & 50 & 500 & 5.895 & 5.071 & 4.454 & 4.114 & 3.749\\
 & 2{,}000 & 2.077 & 1.844 & 1.676 & 1.583 & 1.489 &  & 2{,}000 & 5.549 & 4.705 & 4.071 & 3.711 & 3.307\\
 & 5{,}000 & 2.070 & 1.833 & 1.659 & 1.560 & 1.455 &  & 5{,}000 & 5.426 & 4.578 & 3.946 & 3.584 & 3.176\\
 & 20{,}000 & 2.057 & 1.819 & 1.644 & 1.545 & 1.445 &  & 20{,}000 & 5.397 & 4.548 & 3.913 & 3.550 & 3.139\\
 & 50{,}000 & 2.055 & 1.816 & 1.641 & 1.543 & 1.444 &  & 50{,}000 & 5.392 & 4.541 & 3.906 & 3.543 & 3.132\\
 & \(\infty\) & 2.053 & 1.814 & 1.640 & 1.541 & 1.443 &  & \(\infty\) & 5.387 & 4.537 & 3.903 & 3.539 & 3.127\\
\bottomrule\end{tabular}
\end{table}

\begin{proof}[Proof of Theorem~\ref{thm:vector}(i)]
If \(\sigma=0\), there is nothing to prove. For every entry with finite \(N\) we verified \eqref{eq:rowd} for all tests and both values of \(c\), as described in Section~\ref{sec:rowcheck}, and evaluated the bounds and the conditions of Lemmas~\ref{lem:mid} and \ref{lem:vecends} in ball arithmetic. The number of tests is between 5 and 25, and in all cases the sum of the bounds is less than \(\delta\).
\end{proof}

The two cases with \(d=12\) in Section~\ref{sec:months} are proved in the same way.

\subsection{Verification of the test functions}\label{sec:rowcheck}

It remains to explain how \eqref{eq:rowd} is verified on the unbounded region \(|x|\le r\). At \(r=0\) both sides are equal to one. We therefore divide the difference of the two sides by \(r^2\) and show that the quotient is a smooth function with a constant sign.

Write \(x=rm\) with \(|m|\le1\), and let \(S=a(1-1/D)+bx/D\) with \(D=\sqrt{1+2c^2r^2}\) be the exponent in \eqref{eq:rowd}. We put
\[
 \epsilon=\frac{2c^2}{D^2+D},\qquad p=\frac{bm}D+a\,r\epsilon,\qquad
 E_2(S)=\frac{e^S-1-S}{S^2}.
\]
Then \(1-1/D=r^2\epsilon\), and therefore \(S=rp\) and \(S-bx=r^2(a\epsilon-bmr\epsilon)\). Since \(e^S=1+S+S^2E_2(S)\), we get
\begin{equation}\label{eq:gam}
 \frac{e^S-1-bx-Bx^2-Cr^2}{r^2}=\Gamma(r,m),\qquad
 \Gamma=a\epsilon-bmr\epsilon+p^2E_2(rp)-Bm^2-C .
\end{equation}
The function \(\Gamma\) is smooth on \([0,\infty)\times[-1,1]\), and we have to show that it is negative.

We begin with large \(r\). Since \(1-1/D\le1\) and \(|x|/D\le1/(\sqrt2c)\), we have \(e^S\le M\) with \(M=\exp(a_++b/(\sqrt2c))\). If \(B>0\), then \(bx+Bx^2\ge-b^2/(4B)\), and \(\Gamma<0\) as soon as \(Cr^2>M-1+b^2/(4B)\). If \(B\le0\), then \(bx+Bx^2+Cr^2\ge(B+C)r^2-br\), and \(\Gamma<0\) as soon as \((B+C)r^2-br>M-1\). In all tests \(C>0\) and \(B+C>0\), so only a bounded rectangle \([0,r_1]\times[-1,1]\) is left.

This rectangle is divided into smaller ones. On each of them \(\Gamma\) is enclosed in two ways, directly and by its value at the centre plus enclosures of the two partial derivatives. The functions \(E_2\) and \(E_2'\) are increasing, since \(E_2(S)=\int_0^1(1-z)e^{zS}\,dz\), so they are enclosed by their values at the endpoints. A rectangle on which the upper bound is not negative is halved. The subdivision terminated for all tests.

\subsection{Proofs of Theorem~\ref{thm:vector}(ii) and Proposition~\ref{prop:smallrisk}}\label{sec:veclimit}

\begin{proof}[Proof of Theorem~\ref{thm:vector}(ii)]
Fix \(d\), \(\delta\), \(Q\) and a finite list of tests, and let \(N\to\infty\). By \eqref{eq:kappa} all numbers \(k\) are \(O(1/N)\). Consequently \(R\) and \(\ell\) tend to \(Q\), \(A\) tends to \(K\sqrt{2L\eta_0}\), \(\varrho\sqrt{\eta_0}\) tends to zero, and \((1+x/N)^N\to e^x\). The bounds \eqref{eq:midbound}, \eqref{eq:largebound} and \eqref{eq:smallbound} converge, in this order, to
\begin{equation}\label{eq:limitbounds}
\begin{gathered}
 \frac{e^{-aQ+\eta_0(B+dC)}}{F_d(bK\sqrt{2L\eta_0})},\qquad e^{-aQ+\eta_0dC},\\[1.5ex]
 \frac{e^{-aQ+\eta_0(B+dC)}}{F_d\bigl(b(K\sqrt{2L\eta_0}-Q/\sqrt2)\bigr)} .
\end{gathered}
\end{equation}
The right sides of \eqref{eq:side} and \eqref{eq:side2} tend to zero while the left sides have positive limits, so these conditions hold for large \(N\). For the third bound this requires \(K\sqrt{2L\eta_0}>Q/\sqrt2\), which was confirmed for the tests used below. None of the bounds depends on the distribution of the observations.

For every column of Table~\ref{tab:vec} we verified \eqref{eq:rowd} for a list of tests and confirmed that the sum of the limits \eqref{eq:limitbounds} is less than \(\delta\) at the value \(K\) in the row \(N=\infty\), both for \(Q=\max\{\sqrt{dL},0.38L\}\) and for the rounded value. The limits do not increase with \(K\). Hence, for every larger \(K\), the sum of the bounds at finite \(N\) is less than \(\delta\) when \(N\) is large enough.
\end{proof}

\begin{proof}[Proof of Proposition~\ref{prop:smallrisk}]
We use a fixed list of tests with the breakpoints \(\eta_j=\bar\eta_jL\), where the numbers \(\bar\eta_j\) do not depend on \(L\) or \(N\). By \eqref{eq:kappa},
\[
 k=O(L/N),\qquad k^2N=O(L^2/N),\qquad \varrho\sqrt{\eta_0}=O(L/\sqrt N),
\]
and \(\log F_d(z)=z-O(\log(1+z))\) as \(z\to\infty\) for fixed \(d\). When \(L/N\) is small, the first two relations show that \(R\) and \(\ell\) differ from \(Q\), and \(A\) from \(K\sqrt{2L\eta_0}\), by at most a small multiple of \(L\). The third one shows that \(\varrho\sqrt{\eta_0}\) is small compared with \(\sqrt L\), as we need for \eqref{eq:largebound}. The last one gives \(f_d(z)\to1\), and therefore \eqref{eq:side} and \eqref{eq:side2} hold for large \(L\) and small \(L/N\).

The three kinds of bounds are thus at most \(\exp\{L(E+\gamma)\}\), where \(\gamma\to0\) as \(L\to\infty\) and \(L/N\to0\), and
\begin{align*}
 E&=\bar\eta_0(B+dC)-aq-bK\sqrt{2\bar\eta_0}&&\text{for \eqref{eq:midbound},}\\
 E&=\bar\eta_0dC-aq&&\text{for \eqref{eq:largebound},}\\
 E&=\bar\eta_0(B+dC)-aq-b\bigl(K\sqrt{2\bar\eta_0}-q/\sqrt2\bigr)&&\text{for \eqref{eq:smallbound}.}
\end{align*}
There are between 14 and 37 tests for each \(d\). We verified \eqref{eq:rowd} for all of them, the inequality \(K\sqrt{2\bar\eta_0}>q/\sqrt2\) for the test at small scales, which gives \(z_0>0\) in \eqref{eq:side2}, and \(E<-1.0002\) for every exponent. When \(\gamma\le0.0001\), the sum of the bounds is at most \(37\,e^{-1.0001L}\), which is less than \(e^{-L}\) for large \(L\).
\end{proof}

\section{Proof for the intervals}\label{sec:region}

\subsection{Proof of Theorem~\ref{thm:region}}

\begin{proof}[Proof of Theorem~\ref{thm:region}]
We show that \(\widehat V\ge f\sigma^2\) with probability at least \(1-\alpha\). Then \(\sigma^2\) can be replaced by \(\widehat V/f\) in the bound of Theorem~\ref{thm:vector}. It suffices to look at the one direction \(u\) in \eqref{tail}, because \(\widehat V\) maximizes over all directions. If \(\sigma=0\), the observations are constant and the theorem is trivial. Otherwise let
\[
 V_i=\min\Bigl\{1,\frac{(u^\top\Delta_i)^2}{\tau\sigma^2}\Bigr\}.
\]
These variables are independent, because the pairs were formed without looking at the values. Since \(\E(u^\top\Delta_i)^2=\sigma^2\) and by \eqref{tail} the truncation removes at most \(\vartheta\sigma^2\), their means are at least \(p\). For \(t>0\) the convex function \(e^{-tv}\) lies below its chord on \([0,1]\), so \(\E e^{-tV_i}\le1-p+pe^{-t}\). By Markov's inequality
\[
 \Pp\Bigl\{\frac1{n_2}\sum_iV_i\le x\Bigr\}\le\bigl[e^{tx}(1-p+pe^{-t})\bigr]^{n_2}.
\]
The right side is smallest for \(e^{-t}=x(1-p)/(p(1-x))\), which is less than one because \(x<p\). It then equals \(\exp[-n_2\,\mathrm{kl}(x,p)]\le\alpha\).

On the complementary event the average of the \(V_i\) exceeds \(x\). Deleting \(j\) pairs lowers it by at most \(j/n_2\), and therefore the kept pairs satisfy
\[
 \widehat V\ge\frac1{n_2}\sum_{i\text{ kept}}(u^\top\Delta_i)^2\ge\tau\sigma^2\Bigl(x-\frac j{n_2}\Bigr)=f\sigma^2 .
\]
By Theorem~\ref{thm:vector} we have \(\|\widehat\mu-\mu\|\le K\sigma\sqrt{2L/N}\) with probability at least \(1-\delta\). By the union bound both events occur together with probability at least \(1-\delta-\alpha\). On their intersection we replace \(\sigma^2\) by \(\widehat V/f\) and use \eqref{eq:linear}. For the other two estimators the argument is the same, with Proposition~\ref{prop:coord} or Theorem~\ref{thm:sun} in place of Theorem~\ref{thm:vector}.
\end{proof}

\subsection{The Student example}\label{sec:student}

We prove the statement in Section~\ref{sec:intervals} about the Student variable with \(5/2\) degrees of freedom. Let \(X\) be this variable, scaled to variance one. By the representation of a Student variable as a normal variable divided by the root of an independent scaled chi-square variable, \(2X^2\) has the beta-prime distribution with parameters \(1/2\) and \(5/4\). Integrating its density gives, with \(z=1/(1+2t)\),
\[
 \E(X^2-t)_+= I_z(1/4,3/2)-t\, I_z(5/4,1/2),
\]
where \(I\) denotes the regularized incomplete beta function. Now let \(\Delta=(X-X')/\sqrt2\) as in \eqref{tail}. Conditionally on the two chi-square variables, \(\Delta\) is normal, and its variance is the average of the two conditional variances of \(X\) and \(X'\). For a fixed number \(y\) the function \((vy^2-25)_+\) is convex in \(v\). If we apply this with the standardized normal variable in place of \(y\) and average, we obtain
\[
 \E(\Delta^2-25)_+\le\E(X^2-25)_+=0.342887\ldots<0.35 .
\]

\section{Computer verification}\label{sec:computer}

The proofs in Sections~\ref{sec:scalar} and \ref{sec:vector} reduce inequalities on a region to finitely many inequalities between numbers. A computer checks these with intervals that contain the exact values, so the results are proved in spite of rounding.

For one mean, the inequalities are the condition \eqref{quad} for each test, by the subdivision of Section~\ref{sec:quadcheck}, and the bound for the sum of the error probabilities. In this way we proved the entries of Table~\ref{tab:scalar}, Lemmas~\ref{lem:contact} and \ref{lem:other}, the multipliers \(K_1\) in Section~\ref{sec:choice} and the multiplier for the 462 splits in Section~\ref{sec:months}. For several means, the inequalities are the condition \eqref{eq:rowd} for each test function, by the subdivision of Section~\ref{sec:rowcheck}, and the bounds and side conditions in Lemmas~\ref{lem:mid} and \ref{lem:vecends} or their limits in Section~\ref{sec:veclimit}. This proves the entries of Table~\ref{tab:vec}, the two cases with \(d=12\) and Proposition~\ref{prop:smallrisk}. The inequality \eqref{eq:poly} was verified exactly, by counting the real roots of a polynomial, and the factors \(f\) in Table~\ref{tab:months} were computed from \eqref{eq:kl} in the same arithmetic as the bounds.

All probability bounds and all computations for one mean use the ball arithmetic of the library Arb, with at least 120 bits. The inequalities \eqref{eq:rowd}, more than 4,000 in number, were verified by two programs that share no code. Both use double precision intervals. The first one assumes that the exponential function in the numerical library has a relative error below \(10^{-12}\). The second one encloses the exponential function by its Taylor polynomial with an explicit remainder, and it assumes only that the processor follows the IEEE standard for arithmetic operations and the square root. The probability bounds for several means were also evaluated by two independent programs. Ordinary floating point arithmetic is used only to find the tests, for Table~\ref{tab:needed} and for the examples in Section~\ref{sec:invoices}.

The theorems concern the exact minimizer. In Section~\ref{sec:months} the equations \eqref{eq:jointweights} were solved until they held up to \(10^{-10}\), relative to \(Q\) and to \(\widehat s\). The programs, the tests and a list of the computations with their settings are in the accompanying package.

\section{Discussion}\label{sec:discussion}

If only a finite variance is assumed and its value is unknown, the error bound for the mean need not be much larger than for Gaussian data. At \(N=5{,}000\) our bound for one mean exceeds the Gaussian bound \eqref{eq:gaussavg} by 31\% at \(\delta=0.05\) and by 15\% at \(\delta=0.001\), and beyond a few hundred observations these numbers hardly depend on the sample size.

For several means a gap remains. The certified multipliers are 1.36 to 1.52 times the largest of the other values in Table~\ref{tab:needed}, and we do not know how much of this is due to the proof and how much to the estimator. Moreover, the bound depends on \(\Sigma\) only through its largest eigenvalue, so separate estimates are better when \(\tr\Sigma\) is close to \(\sigma^2\). Is there one estimator, with explicit multipliers, whose bound is for every \(\Sigma\) almost as small as the smaller of the two?

\section*{Data availability}
The Online Retail data \cite{uci} are available under CC BY 4.0. The accompanying package, in the ancillary files of the arXiv version of this paper, contains the derived amounts, the sampling routines and the programs of Section~\ref{sec:computer}.

\section*{Funding}
No grant specifically supported this research.

\section*{Competing interests}
The author reports no competing interests.

\section*{Acknowledgements}
The author conceived the research problem, established the mathematical framework, formulated the main theoretical objectives, and developed the overall research methodology, with particular emphasis on finite-sample guarantees. AI tools (OpenAI Codex, Anthropic Claude, and Google Gemini) were used as research assistants throughout the project, contributing to several technical arguments, including the bound for multiple means and the scale-refitting argument at the test point. The author developed the overall structure of the proofs, assessed and integrated the AI-assisted contributions, examined the assumptions and limitations of the results, and independently verified the final mathematical arguments. AI tools also assisted with proof development, literature searches, code implementation, numerical experiments, and manuscript preparation. The author takes full responsibility for the originality, mathematical correctness, and conclusions of the work.

\setlength{\bibsep}{3pt plus 1pt}

\end{document}